\documentclass[11pt,a4paper]{article}
\usepackage[T1]{fontenc}
\usepackage{lmodern}
\usepackage[margin=25mm,headheight=26pt]{geometry}
\usepackage{amsmath,amssymb,amsthm,mathtools}
\usepackage{booktabs,tabularx,array,enumitem,microtype}
\usepackage[dvipsnames]{xcolor}
\usepackage[colorlinks=true,linkcolor=MidnightBlue,citecolor=MidnightBlue,urlcolor=MidnightBlue]{hyperref}
\usepackage[nameinlink,noabbrev]{cleveref}
\usepackage[ruled,vlined]{algorithm2e}
\usepackage{authblk}

\usepackage{fancyhdr}
\setlist[enumerate]{leftmargin=*,itemsep=3pt,topsep=4pt}
\setlist[itemize]{leftmargin=*,itemsep=3pt,topsep=4pt}
\allowdisplaybreaks[1]

\newtheorem{theorem}{Theorem}[section]
\newtheorem{lemma}[theorem]{Lemma}
\newtheorem{assumption}[theorem]{Assumption}
\newtheorem{proposition}[theorem]{Proposition}
\newtheorem{corollary}[theorem]{Corollary}
\newtheorem{definition}[theorem]{Definition}
\newtheorem{example}[theorem]{Example}
\theoremstyle{remark}

\newcommand{\R}{\mathbb R}
\newcommand{\Z}{\mathbb Z}
\newcommand{\N}{\mathbb N}
\newcommand{\E}{\mathbb E}
\newcommand{\1}{\mathbf 1}
\newcommand{\Y}{\mathcal Y}
\newcommand{\XN}{\mathcal X^N}
\newcommand{\TV}{\mathrm{TV}}

\newcommand{\norm}[1]{\lVert #1\rVert_*}
\newcommand{\ip}[2]{\langle #1,#2\rangle_*}
\newcommand{\dtv}[2]{\lVert #1-#2\rVert_{\TV}}
\newcommand{\eps}{\varepsilon}
\newcommand{\X}{\mathcal X}

\newcommand{\Sset}{\mathcal S}
\newcommand{\Dset}{\mathcal D}

\DeclareMathOperator{\spanZ}{span_{\mathbb Z}}
\DeclareMathOperator{\spanR}{span_{\mathbb R}}

\usepackage{comment}

\newif\ifpreuves
\preuvestrue

\ifpreuves
\else
  \excludecomment{proof}
\fi

\begin{document}

\title{Macroscopic cutoff for a constrained switch chain}

\author[1,2]{Alexandra Kortchemski}
\author[1,2]{Ana Bu\v{s}i\'{c}}
\author[1,2]{Laurent Massouli\'{e}}

\affil[1]{Inria Paris, France}
\affil[2]{DI/ENS, PSL University, Paris, France}

\date{}
\maketitle

\begin{abstract}
    We establish worst-case total variation cutoff for the macroscopic projection of a type-constrained switch chain on bipartite matchings. A fixed compatibility graph specifies the allowed pairs of types, and the projected chain records the number of matched pairs of each type. The states of the chain are contingency tables with fixed row and column sums, and with structural zeros at the forbidden type pairs. With the compatibility graph and type proportions held fixed, and under explicit irreducibility and feasibility assumptions, we prove that, as the number \(N\) of matched pairs tends to infinity,
    \[
    t_{\mathrm{mix}}^N(\varepsilon)
    =\frac{N}{\lambda_{\mathrm{eq}}}\log N+O_{\varepsilon}(N),
    \qquad \varepsilon\in(0,1),
    \]
when switch proposals occur at rate one. The constant \(\lambda_{\mathrm{eq}}>0\) is determined by the linearized fluid dynamics at equilibrium. We also give a necessary and sufficient criterion for asymptotic irreducibility, combining algebraic and geometric conditions. The cutoff proof relies on quantitative control of the stochastic dynamics around its deterministic fluid trajectory up to the mixing time scale. Uniformly over all initial states, we estimate the deterministic distance to equilibrium and separately control stochastic deviations from the fluid approximation. These estimates identify when the deterministic distance becomes comparable to fluctuations of order $\sqrt{N}$. A coupling argument, combined with a local smoothing estimate, then completes the mixing-time upper bound. 
\end{abstract}

\section{Introduction}

The switch Markov chain is a natural dynamics for randomizing a graph while preserving its degrees. Let $\mathcal{G}_N^d$ be the set of simple graphs on $N$ vertices with degree sequence $d$.
A switch selects two edges $(x,y),(x',y') \in E(G)$ of a graph $G \in \mathcal{G}_N^d$, chooses a re-pairing of their endpoints, $(x,y'),(x',y)$ or $(x,x'),(y,y')$, and performs the replacement if the resulting graph is simple; otherwise, the transition is rejected. The obtained Markov chain is reversible.

Denote by $P_t^N$ its transition semigroup, $\pi_N$ the unique stationary law under ergodicity, and define the total variation distance to stationarity, and the mixing time up to precision $\varepsilon$

\[
d_N(t)=
\max_{X\in \mathcal{G}_N^d}
\|P_t^N(X,\cdot)-\pi_N\|_{\mathrm{TV}},
\qquad
t_{\mathrm{mix}}^N(\varepsilon)=
\inf\{t\ge0:d_N(t)\le\varepsilon\}.
\]

The convergence of the switch Markov chain to equilibrium has been studied extensively, and rapid mixing was proved under various assumptions. Rapid mixing means that the mixing time $t_{\mathrm{mix}}^N(\varepsilon)$ is bounded polynomially in $N$ and $\log(1/\varepsilon)$. 

This leaves open the finer and more difficult question of whether the convergence to equilibrium occurs abruptly, or in other words whether the switch Markov chains presents a cutoff.

The cutoff phenomenon describes a sharp transition to equilibrium for a sequence of Markov chains: the total variation distance drops from near one to near zero over a time interval that is negligible compared with the mixing time. Cutoff is equivalently expressed by
\[
    \frac{t_{\mathrm{mix}}^N(\varepsilon)}
         {t_{\mathrm{mix}}^N(1-\varepsilon)}
    \xrightarrow[N \to +\infty]{} 1,
    \qquad 0<\varepsilon<\frac12.
\]

Classical examples of cutoff arise and were discovered in card shuffling \cite{diaconis1981generating,aldous1986shuffling}. In particular, the random transpositions on the symmetric group $S_N$ model exhibits cutoff at $N \log N / 2$. See \cite{levin2017markov} for an introduction to mixing times and cutoff. Many other processes exhibit cutoff, but proof methods remain mostly problem specific. Developing criteria that explain this phenomenon across different models remains an active area of research. Recent progress includes cutoff criteria for non-negatively curved Markov chains \cite{salez2024chains} and, under the product condition, for diffusions with non-negative Bakry-\'Emery curvature started from deterministic initial states \cite{salez2026diffusions}.

\cite{barbour2026convergence} establish cutoff for density-dependent Markov jump processes approaching a stable fluid equilibrium, with a constant window around the time when the deterministic displacement reaches the fluctuation scale. A central question they address is at what point does a large stochastic system approaching a stable equilibrium become indistinguishable from its equilibrium fluctuations. Our setting fits their framework near equilibrium. However, identifying an explicit worst-case cutoff time requires a global analysis of the constrained switch chain. Trajectories starting far from equilibrium particularly near or on the boundary, require special attention. In the same vein, we establish a necessary and sufficient criterion for irreducibility for all sufficiently large admissible \(N\), accounting for possible obstructions at the boundary.

Specifically for the switch Markov chain, early work \cite{kannan1999simple} established
rapid mixing in near-regular bipartite settings. Subsequent results include regular graphs \cite{cooper2007sampling,cooper2012corrigendum}, half-regular bipartite graphs \cite{miklos2013towards}, and degree sequences satisfying stability conditions \cite{gao2021mixing}. \cite{erdos2022unified} developed a unified approach that proves rapid mixing for $P$-stable families, i.e. families of degree sequences in which a small perturbation of the sequence changes the number of realisations by at most a polynomial factor, in the undirected, bipartite and directed settings. A recent preprint by OpenAI \cite{openai2026polynomial} establishes polynomial mixing for every graphical degree sequence in the simple undirected setting.

Much sharper estimates are available for regular bipartite graphs. For fixed degree, \cite{tikhomirov2023sharp} proved Poincar\'e and logarithmic Sobolev inequalities yielding an $O(n\log^2 n)$ mixing-time bound. Their subsequent comparison method for regularized modified logarithmic Sobolev inequalities \cite{tikhomirov2024regularized} gives the optimal order $O(n\log n)$, up to a constant depending on the degree. These results compare the dynamics on simple graphs with dynamics arising from the configuration model. In the bipartite configuration model, labelling the $N$ half-edges on each side identifies configurations with permutations in \(S_N\). Under this identification, the switch chain is the random transposition chain.

For non-bipartite configurations, the corresponding dynamics acts on perfect matchings of $2N$ labelled objects. \cite{diaconis2002matchings} established cutoff for a natural two-pair rewiring dynamics, and Olesker-Taylor \cite{olesker2023rewiring} extended this analysis to rewiring $k$ pairs. 
Passing from labelled configurations to multigraphs is a projection and provides an upper bound on the mixing time. A matching lower bound for the multigraph chain can be obtained by a coupon collector argument. Alternatively, cutoff can also be obtained through log-Sobolev inequalities as explained in \cite{tikhomirov2024regularized}.

In this paper, we study the question of cutoff for a constrained switch chain in which vertex types determine which connections are allowed. We prove cutoff for the macroscopic switch chain that records the numbers of edges between types.

We introduce compatibility constraints at the level of types. More precisely, we work with perfect matchings between two sets of $N$ vertices. Each vertex has a type, and a fixed bipartite graph $G (V_\ell\sqcup V_r,E)$ specifies which pairs of types may be matched. The numbers of vertices of the different types are $Np_i$ on the left and $Nq_j$ on the right, where $p$ and $q$ are fixed positive rational probability vectors. We consider admissible values of $N$ for which these quantities are integers. At rate one, two left vertices are sampled independently and uniformly, and their partners are exchanged whenever both new type pairs are allowed by $G$. Non-simple graphs are allowed here. These type constraints are motivated by rewiring systems in which the types of the interacting components restrict the bonds that can form, like molecules and cristalline structures.

Our main object is the macroscopic projection $X=(X_{ij})_{(i,j)\in E}$, where $X_{ij}$ counts matched pairs of vertices of types $(i,j)$. Thus $X$ is a nonnegative integer table with row sums $Np_i$, column sums $Nq_j$, and entries forced to zero outside $E(G)$. Its moves are the switches supported on four-cycles of $G$. The uniform law on microscopic matchings induces the
reversible macroscopic law
\[
    \pi_N(X)\ \propto\ \prod_{(i,j)\in E}\frac{1}{X_{ij}!}.
\]

Under the assumptions stated below, we prove worst-case total variation cutoff for this macroscopic chain as $N\to + \infty$, with the compatibility graph $G$ and the type proportions $p,q$ held fixed.

When $G$ is complete bipartite, this macroscopic projection recovers the random transposition chain on contingency tables studied by \cite{simper2024contingency}, whose stationary law is the Fisher--Yates distribution. The compatibility graph therefore extends this model to tables with prescribed structural zeros. The classical Bernoulli--Laplace urn model \cite{diaconis1987bernoulli} is recovered, in the case of two urns and two colours. The generalized Bernoulli-Laplace urn model of \cite{goenka2025urns} provide a further point of comparison. Their dynamics allows simultaneous redistributions according to permutations of the urns, whereas the constraints considered here prescribe which type pairs may occur in a configuration.

Coloured graph dynamics has also been studied by \cite{almendra2026degreecolor}. They consider switches that preserve both vertex degrees and the number of edges between each pair of colours. They call these quadratic Markov moves and prove that they connect any two multigraphs with a fixed degree sequence and fixed numbers of edges between each pair of colours. In our model, the numbers of edges of allowed type pairs evolve; only the endpoint margins and the forbidden type pairs are fixed.

Compatibility constraints make irreducibility a substantive issue. For every fixed admissible $N$ with nonempty state space, the microscopic and macroscopic chains are irreducible simultaneously: macroscopic moves lift to microscopic switches, and matchings with the same table can be connected by switches that leave that table unchanged. The microscopic problem is therefore a perfect-matching reconfiguration problem on the graph obtained by replacing each type by its labelled endpoints and joining all compatible pairs. \cite{dyer2017perfect} proved that chordal bipartite graphs form the largest hereditary class of bipartite graphs on which the switch chain is irreducible whenever its state space is nonempty.
Here, chordal bipartite means that there is no induced cycle of length greater than four. For arbitrary input graphs,  \cite{bonamy2019reconfiguration} proved that deciding whether two given perfect matchings are connected by switches is PSPACE-complete, even under substantial restrictions on the bipartite graph.

Our irreducibility result at the macroscopic level concerns a fixed compatibility graph and fixed margin proportions as $N$ grows. We give a necessary and sufficient criterion, combining algebraic and geometric conditions, for irreducibility for all sufficiently large admissible $N$.

Our main cutoff result is the following. All necessary notation in the statement is defined in \Cref{sec:model,sec:irreducibility,sec:macro_chain_fluid_drift}.

\begin{theorem}\label{thm:main}
Under conditions \eqref{irred:ass-lattice} and \eqref{irred:ass-faces} and Assumption \ref{ass:interior}, with $\dim F >0$, along all admissible $N\to\infty$,
\begin{equation}\label{eq:main}
 t_{\rm mix}^N(\eps)
 =T_N+O_\eps(N),\qquad
 T_N:=\frac{N}{\lambda_{\rm eq}}\log N,
 \qquad 0<\eps<1.
\end{equation}
More precisely,
\begin{equation}\label{eq:window}
 \lim_{a\to\infty}\liminf_{N\to\infty}d_N(T_N-aN)=1,
 \qquad
 \lim_{a\to\infty}\limsup_{N\to\infty}d_N(T_N+aN)=0.
\end{equation}
Thus the macroscopic constrained switch chain demonstrates a total-variation cutoff at $T_N$, with $N$ a valid window
scale.
\end{theorem}

Both limits in $N$ are taken through admissible integers.
For each fixed $\varepsilon$, the constant implicit in
$O_\varepsilon(N)$ may depend on the fixed data $G,p,q$ and on
$\varepsilon$, but not on $N$.

The outline of the paper is the following.

\Cref{sec:model} describes the model. Both the macroscopic and the microscopic constrained switch chains are defined.

\Cref{sec:irreducibility} discusses irreducibility.  

\Cref{sec:macro_chain_fluid_drift} defines the transition rates of the macroscopic constrained switch chain, as well as its unique stationary law, generator, drift and entropy. All necessary notation for \cref{thm:main} is defined. 

\Cref{sec:intuition} outlines the proof strategy for \cref{thm:main}.

\Cref{sec:fluid_solution} studies the continuous limit of the evolution of the macroscopic constrained switch chain, establishes the trajectory's uniqueness and uniform convergence of the fluid limit.

\Cref{sec:sharp_det_rate} establishes an exponential rate contraction over time of the distance between the fluid limit and the equilibrium point. This rate corresponds to the largest eigenvalue of the differential of the drift, which also appears in \cref{thm:main}.

\Cref{sec:fluct} studies the distance of the fluid limit to the real trajectory of the normalized macroscopic constrained chain. It establishes the time needed for the chain to enter the neighbourhood of the equilibrium point $y^*$ from any starting point, possibly on the boundary, and then local contraction estimates inside it. Finally, it establishes tightness at scale $\sqrt{N}$ of the distance from the chain to its equilibrium point at time $T_N$. More precisely, for every $\varepsilon>0$, there exists a constant $R$, independent of $N$, such that this distance is at most $R\sqrt{N}$ with probability at least $1-\varepsilon$ for all sufficiently large admissible $N$.

\Cref{sec:bbl} serves the purpose of finishing to contract the distance of the chain to equilibrium after time $T_N$. To this end, a result from \cite{barbour2026convergence} is adapted.

\Cref{sec:upper} proves the upper bound on the mixing time by introducing a coupling and combining previous estimates.  

\Cref{sec:lower} establishes the desired lower bound on the mixing time.

\section{Model}
\label{sec:model}

Consider a finite bipartite graph $G=(V,E)$ with $V=V_\ell\sqcup V_r$. Let $(p_i)_{i\in V_\ell}$ and $(q_j)_{j\in V_r}$ be positive rational weights satisfying
\[
  \sum_{i\in V_\ell}p_i=1,
  \qquad
  \sum_{j\in V_r}q_j=1.
\]
The vertices of $G$ represent types. We identify an allowed
edge with a pair $(i,j)\in V_\ell\times V_r$ and write $j\sim i$
(equivalently, $i\sim j$) when $(i,j)\in E$. $G$ plays the role of a compatibility graph between types. 

The graph $G$ and the
weights $p,q$ are fixed as $N$ varies. The weights $p,q$ are called margins.

We consider integers $N$ for which every $Np_i$ and $Nq_j$ is integral. Such positive integers are called admissible. Introduce mutually disjoint sets $V^N(i)$ and $V^N(j)$ of respective cardinalities $Np_i$ and $Nq_j$, and put
\[
 V^N_\ell=\bigsqcup_{i\in V_\ell}V^N(i),
 \qquad
 V^N_r=\bigsqcup_{j\in V_r}V^N(j).
\]

The elements of these sets are labelled vertices of the corresponding types, in particular $|V_\ell^N| = |V_r^N| = N$.

Let $\mathcal{G}^N$ be the set of perfect matchings $m:V^N_\ell\to V^N_r$ satisfying the type constraints materialized by $G$
\[
 u\in V^N(i),\ m(u)\in V^N(j)
 \quad\Longrightarrow\quad (i,j)\in E(G).
\]

This set is nonempty: partition each left-type block into blocks of size $X_{ij}$, do the same for each right-type block, and match the corresponding blocks bijectively.

Here a perfect matching is a bijection from $V_\ell^N$ to $V_r^N$. 

Consider a chain on $\mathcal{G}^N$ where an evolution step of the dynamic is called a switch.

A microscopic (as opposed to macroscopic, defined later) switch on $m \in \mathcal{G}^N$ exchanges the images $m(u_1), m(u_2) \in V_r^N$ of two distinct left vertices $u_1,u_2 \in V_{\ell}^N$ and leaves all other images unchanged. If their left types are $i_1,i_2$, that is $u_1 \in V^N(i_1), u_2 \in V^N(i_2)$, and their image types are $j_1,j_2$, that is, $m(u_1) \in V^N(j_1), m(u_2) \in V^N(j_2)$, the switch is legal exactly when $(i_1,j_2),(i_2,j_1) \in E$. The left types may coincide, as may the right types.

To make an evolution step, at rate one, choose an ordered pair $(u_1,u_2)$ independently and uniformly from $V^N_\ell$ (a repeated choice produces no change), and exchange their images whenever the switch is legal. Thus sampling is with replacement, and an illegal proposal produces no change. Write $m(t)$ for this continuous-time microscopic switch chain.

For admissible $N$, put
\[
 \mathcal{X}^N=
 \left\{X\in\mathbb{Z}_+^E:
 \sum_{j\sim i}X_{ij}=Np_i\ \text{for all } i \in V_{\ell},
 \quad
 \sum_{i\sim j}X_{ij}=Nq_j\ \text{for all } j \in V_{r}
 \right\}.
\]

Every microscopic matching \(m\in\mathcal G^N\) induces a table
\(X(m)\in\mathcal X^N\), defined by
\[
    X_{ij}(m)
    :=
    \#\left\{
        u\in V^N(i):
        m(u)\in V^N(j)
    \right\},
    \qquad (i,j)\in E.
\]
Thus \(X_{ij}(m)\) is the number of matched pairs $(u,m(u))$ whose left endpoint $u$
has type \(i\) and whose right endpoint $m(u)$ has type \(j\). For $e = (i,j) \in E$, we also write $X_e = X_{ij}$.

Conversely, for $X\in\mathcal X^N$, the set of matchings which induce the same table $X$ is 
\[
\{m\in\mathcal G^N:X(m)=X\}.
\]

Thus $\mathcal{X}^N$ is exactly the set of tables arising from elements of $\mathcal{G}^N$.

Write $X(t) := X(m(t))$ for the table-valued projection of the microscopic chain, and call it the macroscopic chain.

A microscopic switch on $\mathcal{G}^N$ induces a macroscopic switch on $\mathcal{X}^N$. Consider a microscopic switch on $m \in \mathcal{G}^N$ that exchanges the images of two distinct left vertices $u_1,u_2 \in V_{\ell}^N$. If their left types are $i_1,i_2 \in V_{\ell}$, and their image types are $j_1,j_2 \in V_r$, then $X_{i_1,j_1}$ and $X_{i_2,j_2}$ decrease by one unit, $X_{i_1,j_2}$ and $X_{i_2,j_1}$ increase by one unit. These operations, which are a projection of the microscopic chain define a macroscopic switch. For distinct left types and distinct right types, a switch involving left types $i_1,i_2$ and right types $j_1,j_2$ is admissible if and only if $(i_1,j_1,i_2,j_2)$ is a $4$-cycle in $G$. Microscopic switches with equal left types or equal right types leave the table unchanged; they are part of the microscopic chain, but they leave the macroscopic state unchanged.

In what follows, we often omit the qualifier constrained when referring to the macroscopic or microscopic switch chain.

\section{Irreducibility assumption}
\label{sec:irreducibility}

In this section, we discuss irreducibility. We start by discussing a lattice generation assumption, which under the assumption $\mathcal{Y} \cap (0,\infty)^E \neq \emptyset$, is necessary but not sufficient because of boundary issues. We then discuss a sufficient condition for irreducibility that is deduced from previous works, but that requires checking a condition separetely for every $N$. Finally, we prove a necessary and sufficient algebraic and geometric condition for irreducibility that is independent of $N$ and true for large enough $N$. This condition constitutes one of the main contributions of this work.

\subsection{Discussion around a lattice generation assumption}

Given two states $X,X' \in \mathcal{X}^N$, can one be transformed into the other by a finite sequence of admissible macroscopic switches? The macroscopic chain is irreducible if this is possible for every pair of states in $\mathcal{X}^N$.

Define
\[
 F=\left\{h=(h_{ij})_{(i,j)\in E}\in\mathbb{R}^E:
 \sum_{j\sim i}h_{ij}=0\ \text{for all } i\in V_\ell,
 \quad
 \sum_{i\sim j}h_{ij}=0\ \text{for all } j\in V_r
 \right\}.
\]

In particular, differences of tables of $\mathcal{X}^N$ with the same margins belong to $F$. 


For every $4$-cycle in $G$ 
\[
 e=(i_1,j_1),\quad f=(i_2,j_2),\quad
 e'=(i_1,j_2),\quad f'=(i_2,j_1),
\]
where $i_1 \neq i_2$, $j_1 \neq j_2$ and all four edges belong to $E$, that is representing an admissible switch, define and denote the oriented increment
\[
 \xi_s=-\mathbf e_e-\mathbf e_f+\mathbf e_{e'}+\mathbf e_{f'}\in F.
\]

Here $(\mathbf{e}_e)_{e \in E}$ is the canonical basis of $\mathbb{R}^E$. The oriented macroscopic switch $s$ consumes one unit from $e,f$ and produces one unit on $e', f'$. The reverse orientation exchanges the consumed and produced pairs.

Choose one orientation for each unoriented $4$-cycle and denote the resulting set by $\mathcal{S}_+$. Let $\bar{\mathcal{S}}_+$ be the set of reverse orientations. For $s\in \mathcal{S}_+$, its reverse $\bar{s} \in \bar{\mathcal{S}}_+$ has increment $\xi_{\bar{s}} = - \xi_s$. Each unoriented $4$-cycle is counted only once in $\mathcal{S}_+$. Let $\mathcal{S} = \mathcal{S}_+ \cup \bar{\mathcal{S}}_+$.

Starting at a state $X\in\mathcal X^N$, a proposed macroscopic switch is legal if the resulting state is nonnegative. In particular, $X\mapsto X+\xi_s$ is legal exactly when $X_e,X_f\ge1$, and $X\mapsto X-\xi_s$ is legal exactly when $X_{e'},X_{f'}\ge1$. Since $\xi_s\in F$, a legal move automatically preserves the margins. 

Define 
\[
 \mathcal{Y}=\left\{x\in[0,1]^E:
 \sum_{j\sim i}x_{ij}=p_i\ \text{for all } i\in V_\ell,
 \quad
 \sum_{i\sim j}x_{ij}=q_j\ \text{for all } j \in V_r
 \right\},
\]
as it will sometimes be more convenient to consider elements of $\mathcal{Y}$ instead of elements of $\mathcal{X}^N$.
Indeed,
$$
X/N \in \mathcal{Y} \text{ for } X \in \mathcal{X}^N, \quad \mathcal{X}^N = (N \mathcal{Y}) \cap \mathbb{Z}^E.
$$

$\mathcal{Y}$ is compact and convex. The difference of elements from $\mathcal{Y}$ is in $F$. Its elements are nonnegative edge weights with prescribed margins $p,q$ or fractional matchings with those prescribed margins. Every $x \in \mathcal{Y}$ has total mass $\sum_{e\in E} x_e =1$.

Consider the following lattice-generation condition.

\textbf{Lattice-generation condition}:
\begin{align*}
 F_{\mathbb{Z}}:=F\cap\mathbb{Z}^E
   =\operatorname{span}_{\mathbb{Z}}\{\xi_s:s\in\mathcal{S}_+\}.
\label{cond:F_Z}
\end{align*}
Here $\operatorname{span}_{\mathbb Z}$ denotes all integer linear combinations. This is condition \eqref{irred:ass-lattice} below.

This condition guarantees that the difference between two states $X,X' \in \mathcal{X}^N$ can be represented as a sum of a finite number of increments chosen from $\{ \xi_s, -\xi_s : s \in \mathcal{S}_+ \}$. When $\mathcal{Y}$ contains a strictly positive point, that is, $\mathcal{Y} \cap (0,\infty)^E \neq \emptyset$, it is necessary for irreducibility for all sufficiently large admissible $N$, as proved in \cref{irred:thm-irreducibility}. 

It however does \emph{not} by itself imply irreducibility: it is not clear whether there exists an ordering of the increments such that intermediate states remain non-negative. This is where the main difficulty lies.

\begin{example}
Consider the bipartite graph $G$ with
\[
V_\ell=\{1,2,3,4\},
\qquad
V_r=\{1,2,3,4\}, \quad \text{assumed to be disjoint labelled copies of } \{1,2,3,4\},
\]
whose adjacency matrix is
\[
A_G=
\begin{pmatrix}
1&0&1&1\\
1&1&0&1\\
1&1&1&0\\
1&0&0&0
\end{pmatrix}.
\]

Rows index left types and columns index right types,
so $(A_G)_{ij}=1$ exactly when $(i,j)\in E$.

We identify elements of $\mathbb{R}^E$ with $4\times4$ matrices whose entries outside $E$ are zero. With this convention, the three switch increments are
\[
\xi_{12}=
\begin{pmatrix}
-1&0&0&1\\
1&0&0&-1\\
0&0&0&0\\
0&0&0&0
\end{pmatrix},
\qquad
\xi_{13}=
\begin{pmatrix}
-1&0&1&0\\
0&0&0&0\\
1&0&-1&0\\
0&0&0&0
\end{pmatrix},
\qquad
\xi_{23}=
\begin{pmatrix}
0&0&0&0\\
-1&1&0&0\\
1&-1&0&0\\
0&0&0&0
\end{pmatrix}.
\]

The subscripts $12,13,23$ specify the two left types in the respective 4-cycles. For example, \(\xi_{12}\) removes one unit from the edges \((1,1)\) and \((2,4)\), and adds one unit to the edges \((1,4)\) and \((2,1)\).

One can verify by computation that these switch increments generate the full integer lattice \(F_{\mathbb Z}\). 

Take $p_i=q_j=1/4$ and $N=4$.
Nevertheless, consider the two states
\[
X=
\begin{pmatrix}
0&0&1&0\\
0&0&0&1\\
0&1&0&0\\
1&0&0&0
\end{pmatrix},
\qquad
Y=
\begin{pmatrix}
0&0&0&1\\
0&1&0&0\\
0&0&1&0\\
1&0&0&0
\end{pmatrix}.
\]

Their difference is indeed an integer combination of switches:
\[
Y-X
=
\xi_{12}-\xi_{13}+\xi_{23}.
\]

However, neither \(X\) nor \(Y\) admits any legal switch among $\pm \xi_{12}, \pm \xi_{13},\pm \xi_{23}$. 
\end{example}

The lattice-generation condition can be repaired with the following connectivity requirement. 

\begin{assumption}[Irreducibility]\label{ass:MB}
\begin{align*}
 \mathcal{Y} \cap (0,\infty)^E \neq \emptyset, \quad F_{\mathbb{Z}} := F \cap \mathbb{Z}^E =\spanZ \{\xi_s:s\in\mathcal{S}_+\},
\end{align*}
and, for every admissible $N$ for which $\mathcal{X}^N\neq\varnothing$, the graph on $\mathcal{X}^N$ in which $X$ and $X+\varepsilon\xi_s$ are adjacent whenever $s\in\mathcal{S}_+$, $\varepsilon\in\{-1,1\}$, and $X+\varepsilon\xi_s\in\mathbb{Z}_+^E$, is connected.
\end{assumption}

The connectivity part of Assumption \ref{ass:MB} is precisely irreducibility of the macroscopic chain. The following lemma shows that is also implies irreducibility of the microscopic chain.

\begin{lemma}\label{lem:micro-irred}
Under Assumption~\ref{ass:MB}, both the microscopic and the macroscopic switch chain on $\mathcal{G}^N$ and $\mathcal{X}^N$, respectively, are irreducible for every admissible $N$ with $\mathcal{X}^N \neq \emptyset$.
\end{lemma}
\begin{proof}
Let $m,m'\in\mathcal{G}^N$, with associated macroscopic tables $X,X' \in\mathcal X^N$. By the connectivity part of Assumption~\ref{ass:MB}, there is a sequence of non-negative macroscopic switch moves connecting $X$ to $X'$. Every such move can be lifted to the microscopic chain: if the move consumes one edge of type $(i_1,j_1)$ and one of type $(i_2,j_2)$, choose any two corresponding left vertices and exchange their images. The required source counts are positive, and thus the corresponding switch is legal.

It remains to connect two microscopic matchings having the same macroscopic table $X$. Fix a right type $j$. A matching partitions the labelled vertices of $V^N(j)$ according to the type of their preimage. Two such partitions with the same block sizes can be transformed into one another by transpositions of two right vertices currently assigned to different left types. Each transposition is realised by exchanging the images of two left vertices whose images both have right type $j$; this is an allowed microscopic switch and leaves the macroscopic table unchanged. After doing this for every $j$, the two matchings send each left-type block to the same labelled set of right vertices. Within a fixed left type $i$, the remaining discrepancy is a permutation, hence a product of transpositions; each is realised by exchanging the images of two left vertices of the same type $i$. Thus two microscopic matchings are connected within $\{ m \in \mathcal{G}^N : X(m) = X \}$.
\end{proof}

When $\mathcal{Y}$ contains a strictly positive point, the lattice-generation part of Assumption \ref{ass:MB} follows from its connectivity part, as shown in the proof of \cref{irred:thm-irreducibility}. Moreover the connectivity part is $N$ dependent motivating the criteria below in \cref{subsec:nec_suf_irr}.

\subsection{Sufficient condition for irreducibility for any integer \texorpdfstring{$N$}{N}}

In this subsection, we provide a sufficient condition for irreducibility for every admissible $N$ by combining previous results from \cite{golumbic1978perfect} and \cite{dyer2017perfect}. It has the disadvantage to be $N$ dependent, and serves as a comparison point to the necessary and sufficient algebraic and geometry we further provide.

\begin{definition}
Let $G=(V_1\sqcup V_2,E)$ be a finite simple bipartite graph. An edge $(x,y)\in E$ is bisimplicial if
    $$
    \forall x'\in N_G(y),\quad
    \forall y'\in N_G(x),\quad
    (x',y')\in E,
    $$
    where $N_G(x) := \{ y \in V_2 : (x,y) \in E \}$ and $N_G(y) := \{ x \in V_1 : (x,y) \in E \}$.
\end{definition}

Consider the following elimination procedure.

\begin{algorithm}[H]
    \caption{Bisimplicial edge elimination}
    \label{alg:bisimplicial-elimination}
    \While{the current graph contains a bisimplicial edge}{
        Choose a bisimplicial edge $(x,y)$\;
        Delete the vertices $x,y$ and all their incident edges\;
    }
\end{algorithm}

\begin{definition}
A bipartite graph is called a perfect elimination bipartite graph if there exists a run of the bisimplicial edge elimination procedure that removes all its edges. Isolated vertices may remain.
\end{definition}

Recall the compatibility graph $G = (V_\ell \sqcup V_r,E)$. The microscopic switch chain evolves on the perfect matchings of the graph
\[
G^N=(V_\ell^N\sqcup V_r^N,E(G)^N),
\]
where, for $u\in V^N(i)$ and $v\in V^N(j)$,
\[
(u,v)\in E(G)^N
\quad\Longleftrightarrow\quad
(i,j)\in E(G).
\]

The perfect matchings of $G^N$ are exactly the elements of the microscopic state space $\mathcal G^N$. The following proposition then gives a sufficient condition for irreducibility. It applied separetely at each admissible $N$, to obtain irreducibility for every $N$, the condition must hold for every corresponding graph $G^N$.

\begin{proposition}
    If $G^N$ is a perfect elimination bipartite graph and admits a perfect matching, then the microscopic switch chain on $\mathcal G^N$ is irreducible. By projection, the macroscopic switch chain is then also irreducible.
\end{proposition}

\begin{proof}
    Fix an elimination sequence $e_1=(x_1,y_1),\ldots,e_r=(x_r,y_r)$ for $G^N$ whose removal leaves no edges in the graph $G^N$. $M_* := \{e_1,\dots,e_r\}$ is then a perfect matching of $G^N$. We first prove that starting from a perfect matching $M$ of $G^N$, there exists a sequence of switch increments that connects $M$ to $M_*$. 
    
    Write
    $$
    G_i:=G^N-\{x_1,y_1,\ldots,x_{i-1},y_{i-1}\}.
    $$
    Thus $e_i$ is bisimplicial in $G_i$.

    We reason by induction. Starting from the matching $M$, assume that at step $i$ the current matching contains $e_1,\dots,e_{i-1}$, such that its restriction to $G_i$ is still a perfect matching. 

    If $e_i = (x_i,y_i)$ already belongs to the matching $M$, there is nothing to do. Otherwise, since the matching is perfect on $G_i$, there exist $x'_i,y'_i\in V(G_i)$ such that $(x_i,y'_i) \in M$ and $(x'_i,y_i) \in M$. Since $(x_i,y_i)$ is bisimplicial in $G_i$, we have $(x'_i,y'_i)\in E(G_i)$. Hence the switch replacing $(x_i,y'_i)$ and $(x'_i,y_i)$ by $(x_i,y_i)$ and $(x'_i,y'_i)$ is admissible. It inserts $e_i$ without changing any previously fixed edge. The restriction of the resulting matching to $G_{i+1}$ is thus again a perfect matching.

    After $r$ steps, the current matching contains every edge of $M_* = \{e_1,\dots,e_r\}$ and the remaining graph $G_{r+1}$ has no edges. Our induction guarantees that the matching restricted to this graph is a perfect matching. It therefore has no vertices. Thus the final matching is exactly $M_*$.
    We have constructed a switch path from any perfect matching $M$ to the same matching $M_*$. Since every switch can be reversed, any two perfect matchings communicate, which proves irreducibility.
\end{proof}

In particular, \cite{golumbic1978perfect} prove that every chordal bipartite graph is a perfect elimination bipartite graph, which corroborates the irreducibility result for this class from \cite{dyer2017perfect}. Indeed, every chordal bipartite graph with at least one edge has a bisimplicial edge. Deleting its endpoints leaves an induced subgraph, which is still chordal bipartite. Repeating this argument removes all edges.

\cite{golumbic1978perfect} provide a polynomial-time algorithm for recognizing perfect elimination bipartite graphs. In particular, a sufficient condition for a bipartite graph to belong to this class is the absence of an induced subgraph isomorphic to $2K_2$: two vertex-disjoint edges with no additional edge between their four endpoints.

The converse is false ; not every perfect elimination bipartite graph is a chordal bipartite graph. \cite{golumbic1978perfect} however show that a bipartite graph is chordal bipartite if and only if every induced subgraph is a perfect elimination bipartite graph.

\subsection{Necessary and sufficient condition for
irreducibility for sufficiently large \texorpdfstring{$N$}{N}}
\label{subsec:nec_suf_irr}
This subsection is devoted to obtaining a necessary and sufficient condition, that is independent of $N$, for irreducibility of the macroscopic switch chain for great enough admissible integers $N$.

Throughout this subsection, we assume that $\mathcal{Y}$ contains a point positive on every edge. Under this assumption, its relative interior is $\mathcal{Y} \cap (0,\infty)^E$. Assumption \ref{ass:MB} is not assumed in this subsection.

Set the switch directions
$$
\mathcal{D} := \{ \xi_s, -\xi_s : s \in \mathcal{S}_+ \}, \quad R(d) := \{ e\in E : d_e = -1 \} \text{ for } d \in \mathcal{D},
$$
and the relative interior and the relative border of $\mathcal{Y}$ 
$$
\rm ri(\Y) := \Y \cap (0,+\infty)^E, \quad \partial_{\rm rel} \Y := \Y \setminus \rm ri(\Y).
$$

For $z \in \Y$, let
$$
Z(z) := \{ e \in E :z_e = 0 \},
$$
and the associate face
$$
F_{Z(z)} = \{ w \in \Y : w_e = 0, \quad \forall e \in Z(z) \}.
$$

We impose the following two assumptions:
\begin{equation}\tag{L}\label{irred:ass-lattice}
F \cap \mathbb{Z}^E =\spanZ\{\xi_s:s\in\Sset_+\},
\end{equation}

\begin{equation}\tag{H}\label{irred:ass-faces}
\begin{gathered}
\text{For every }z\in\partial_{\mathrm{rel}}\Y
\text{ there exists }d\in\Dset\text{ such that}\\
d_e\geq0 \text{ for all }e\in Z(z), \text{ and}
\sum_{e\in Z(z)}d_e>0.
\end{gathered}
\end{equation}

Condition \eqref{irred:ass-lattice} is exactly the lattice-generation part of Assumption \ref{ass:MB}. Since $F$ is defined by linear equations with integer coefficients, $F = \spanR(F_\mathbb{Z})$. Thus \eqref{irred:ass-lattice} implies 
$$
F = \spanR \{\xi_s : s\in \mathcal{S}_+\},
$$
which will be used in some analytic arguments. The irreducibility proof below uses integer generation.

\begin{theorem}\label{irred:thm-irreducibility}
Assume that $\mathcal{Y}$ contains a point positive on every edge. Assume \eqref{irred:ass-lattice} and \eqref{irred:ass-faces}. There exists
$N_0<\infty$, depending only on $G,p,q$, such that the switch chain on
$\X^N$ is irreducible for every admissible $N\geq N_0$. Moreover, assumptions $(L)$ and $(H)$ are necessary for irreducibility for all sufficiently large admissible $N$.
\end{theorem}

Assumption $(L)$ will be used to prove
\cref{lem:all_XNK_communicate} and Assumption $(H)$ will be used to
prove \cref{lem:XNK_reachedfrom_XN}. Note that it is enough to check Assumption $(H)$ for a single relative interior point of every nonempty proper face.

Let
\begin{equation*}\label{irred:eq-core}
\X^N_{(K)}:=\{x\in\X^N:x_e\geq K\text{ for every }e\in E\}.
\end{equation*}

\begin{lemma}
     Under Assumption \eqref{irred:ass-lattice}, there exists an integer
    $K\geq1$, independent of $N$, such that, for every admissible $N$, all
    elements from $\X^N_{(K)}$ communicate, that is for
    $x,y \in \X^N_{(K)}$ there exists a finite sequence of admissible
    switches from $x$ to $y$.
    \label{lem:all_XNK_communicate}
\end{lemma}

\begin{lemma}
    Under Assumption \eqref{irred:ass-faces}, for every integer $K\geq1$,
    there exists an integer $N_K\geq1$ such that, for every admissible
    $N\geq N_K$, from
    any element of $\X^N$ there exists a finite sequence of admissible
    switches ending in $\X^N_{(K)}$.
    \label{lem:XNK_reachedfrom_XN}
\end{lemma}

We first prove \cref{lem:all_XNK_communicate}.
\begin{proof}
    Let $x,y \in \X^N$. We construct a finite sequence of admissible switches from $x$ to $y$. $x-y \in F \cap \mathbb{Z}^E$.
    Assumption $(L)$ writes $y-x$ as a sum of switches but they are not necessarily admissible. Decompose $y-x$ as a sum of simple alternate cycles:
    $$
    y-x =\eta_1 + \dots + \eta_m.
    $$

    To obtain this decomposition, construct a directed multigraph. Let $h:=y-x$. For each edge $e=(i,j) \in E$ with $h_e>0$, place $h_e$ directed copies from $i\in V_\ell$ to $j\in V_r$; if $h_e<0$, place $-h_e$ copies in the reverse direction. Since $h\in F \cap \mathbb{Z}^E$, the in-degree and out-degree coincide at every vertex.

    This directed multigraph decomposes into directed simple cycles according to the flow decomposition theorem : as long as an edge remains, follow outgoing edges until a vertex repeats, extract a simple directed cycle, and remove one copy of each of its edges. The remaining degrees are still balanced, so the procedure can be repeated until no edge remains.

    Each cycle has even length and corresponds to a vector $\eta_k$ with alternating entries $+1,-1$. 
    
    By construction,
    \begin{align*}
    0 \leq \sum_{k=1}^r (\eta_k)_e \leq h_e, \quad \text{if } h_e >0,  \\
    h_e \leq \sum_{k=1}^r (\eta_k)_e  \leq 0, \quad \text{if } h_e <0.
    \end{align*}
    
    Thus,
    $$
    \min(x_e,y_e)
    \leq
    \left(x+\sum_{k=1}^r\eta_k\right)_e
    \leq
    \max(x_e,y_e)
   \qquad \forall e\in E,\ 0\leq r\leq m.
    $$
    In particular for a given $K \geq 0$, if $x_e,y_e \geq K$
    for every $e\in E$, all intermediate table
    $\left(x+\sum_{k=1}^r\eta_k\right)_e\geq K$
    as well for every $e\in E$ and $0\leq r\leq m$.
    
    Then, Assumption $(L)$ allows to write each $\eta_i$ as a finite
    sum of switches but which are not necessarily admissible.
    
    This can be remedied by choosing the right $K$, independently of $x,y$ and $N$. Denote by $\mathcal{C}$ the finite collection of all alternating cycle vectors supported on simple cycles of $G$.
    For each such cycle $\eta \in \mathcal{C}$, fix a switch decomposition according to Assumption $(L)$
    $$
    \eta=\sum_{l=1}^{m_\eta}d_{\eta,l},
    \qquad d_{\eta,l}\in\Dset,
    $$
    and denote its partial sums by $v_{\eta,t}:=\sum_{l=1}^{t}d_{\eta,l}$ for $ 0\leq t\leq m_\eta$.
    
    Set
    $$
    K:=1+\max\left(
       \{0\}\cup
       \{\|v_{\eta,t}\|_\infty:
          \eta\in\mathcal C,\ 0\leq t\leq m_\eta\}
    \right).
    $$
    This is a finite integer independent of $N,x,y$, since
    $\mathcal C$ is finite and each chosen representation is finite.

    Now take $x,y\in\X^N_{(K)}$ and write
    $$
    y-x = \sum_{k=1}^{m}\eta_k = \sum_{k=1}^{m} \sum_{l=1}^{m_{\eta_k}}d_{\eta_k,l},
    $$
    where each cycle $\eta_k$ is replaced by the corresponding sequence of switches.

    Define the intermediate tables as
    
    $$
    w^{(r)}:=x+\sum_{k=1}^{r}\eta_k,
    \qquad 0\leq r\leq m.
    $$
    The preceding bounds give $w_e^{(r)}\geq K$. Moreover, every intermediate
    table satisfies
    $$
    (w^{(r-1)} + v_{\eta_r,t})_e = w_e^{(r-1)}+(v_{\eta_r,t})_e
    \geq K-\|v_{\eta_r,t}\|_\infty
    \geq1,
    \qquad \forall e\in E, 1 \leq r \leq m, 0 \leq t \leq m_{\eta_r}.
    $$
    Thus all intermediate tables belong to $\X^N$, and every individual switch is admissible. Concatenating the switches gives a path from $x$ to $y$. 
\end{proof}

We now proceed to the proof of \cref{lem:XNK_reachedfrom_XN}.
\begin{proof}
    \textbf{Step 1 :} Send every point of $z \in \Y$ in the
    relative interior of $\Y$.

    If $z$ is already in the relative interior of $\Y$ there is
    nothing to do.
    Otherwise, by Assumption $(H)$ there exists a switch direction
    $d_1 \in \mathcal{D}$ that turns at least one zero coordinate of $z$
    to be strictly positive under a sufficiently small
    positive displacement, while $d_{1,e}\geq0$ at every zero
    coordinate of $z$.

    In particular, $z_e>0$ for every $e\in R(d_1)$, so the minimum
    below is strictly positive. Write $z^{(0)}:=z$. Choose
    $$
    0 < \varepsilon_1 < \min_{e \in R(d_1)} z_e,
    $$
    and let
    $$
    z^{(1)} = z + \varepsilon_1 d_1 \in \Y.
    $$
    $z^{(1)}$ has at least one more strictly positive coordinate
    compared to $z$.
   All previously positive coordinates remain
    strictly positive.
    This procedure is repeated while there remain null coordinates
    in $z^{(i)}$.
    At each iteration, apply $(H)$ to $z^{(k-1)}$ and choose the
    corresponding direction $d_k$. Set
    $$
    z^{(k)}=z^{(k-1)}+\varepsilon_kd_k,
    \qquad
    0<\varepsilon_k<
       \min_{e\in R(d_k)}z_e^{(k-1)}.
    $$
    Each step removes at least one zero coordinate without creating
    any new zero coordinate. The procedure therefore stops after
    at most $|Z(z)|\leq |E|$ steps. Its endpoint, denoted as $z^{(r)}$, has all
    coordinates strictly positive, and hence belongs to
    $\operatorname{ri}(\Y)$.

    \textbf{Step 2 :} Assume conversely that the lemma is false.
    Then there exists an integer $K \geq 1$ such that
    there exists a sequence of admissible integers
    $N_j$ with $N_j\geq j$ such that for every $N_j$
    there exists $x_j \in \X^{N_j}$ from which
    $\X^{N_j}_{(K)}$ can not be reached by a finite
    sequence of admissible switches.

    $\Y$ is compact, and $0 \leq \frac{x_j}{N_j} \leq 1$ so by
    the Bolzano-Weierstrass theorem, there exists a subsequence, which we relabel in the same way, along which
    $$
    \frac{x_j}{N_j} \to z \in \mathcal{Y}.
    $$
    Apply step $1$ to this element $z$ and consider the associated
    $\varepsilon_k$.
    
    The resulting directions $d_1,\ldots,d_r$ and amplitudes
    $\varepsilon_1,\ldots,\varepsilon_r$ are fixed independently of $j$.
    
    For all $k$ with $1\leq k\leq r$, let
    $m_{j,k} := \lfloor N_j \varepsilon_k \rfloor$,
    $$
    x_j^{(k)} := x_j + \sum_{l=1}^k m_{j,l} d_l,
    \quad x_j^{(0)} := x_j.
    $$
    Note that
   $m_{j,l}/N_j\to\varepsilon_l$ for each $l$, and hence
    \begin{align}
    \frac{x_j^{(k)}}{N_j}
    \to_{j \to +\infty}
    z + \sum_{l=1}^k \varepsilon_l d_l = z^{(k)}.
    \label{eq:link_xjk_z}
    \end{align}
    For every $e \in R(d_k)$,
    $$
    \frac{x_{j,e}^{(k-1)} - m_{j,k}}{N_j}
    \to z_e^{(k-1)} - \varepsilon_k > 0.
    $$
    
    Thus $x_{j,e}^{(k-1)}-m_{j,k}>0$ for $j$ great enough. This stands for every $k$ and the number of steps needed to reach the interior of $\Y$ is finite. There are only finitely many pairs $(k,e)$ with $1\leq k\leq r$ and $e\in R(d_k)$. Consequently, for all sufficiently large $j$, these inequalities hold simultaneously for every such pair.
    All intermediate table therefore belong to $\X^{N_j}$. This provides an admissible
    switch path from $x_j$ to $x_j^{(r)}$.
    
    Finally, consider $z^{(r)}$ and let
    $\delta := \min_{e \in E} z_e^{(r)} > 0$.

    By \eqref{eq:link_xjk_z},
    $$
    x_{j,e}^{(r)} \geq \frac{\delta N_j}{2},
    \quad \forall e \in E,
    $$
    for $j$ great enough. Furthermore $N_j \to +\infty$ so for $j$
    great enough, $x_{j,e}^{(r)} \geq K$.

    Thus, we have constructed a path from $x_j$ ending in
    $\X^{N_j}_{(K)}$. This is in contradiction with the
    definition of $x_j$. The lemma is thus true.
\end{proof}

\begin{proof}[Proof of \cref{irred:thm-irreducibility}]
\textbf{Step 1} : We prove that Assumptions $(L)$ and $(H)$ are sufficient to guarantee irreducibility for large enough admissible $N$.

By assumption \eqref{irred:ass-lattice} and \cref{lem:all_XNK_communicate},
there exists an integer $K\geq1$, independent of $N$, such that
all states of $\X^N_{(K)}$ belong to a single communication class
whenever this set is nonempty.
Apply \cref{lem:XNK_reachedfrom_XN} with this value of $K$, and set
$N_0:=N_K$.

Let $N\geq N_0$ be admissible. Given any $x,y\in\X^N$, choose feasible switch paths from $x$ and
$y$ to some $x',y'\in\X^N_{(K)}$, respectively.
By \cref{lem:all_XNK_communicate}, there is also a feasible switch path
from $x'$ to $y'$. Every feasible switch has a feasible reverse,
so we can reverse the path from $y$ to $y'$.
Concatenating these three paths gives a finite switch path from
$x$ to $y$. Hence the transition graph is connected and the chain
is irreducible.

\textbf{Step 2:} We prove that Assumptions $(L)$ and $(H)$ are necessary to guarantee irreducibility.

Assume that the chain is irreducible for every sufficiently large admissible $N$.

We first prove a technical statement. For every $z\in\Y$, there exists
$a\in\Y\cap\mathbb Q^E$ with $Z(a)=Z(z)$.
Indeed, consider the margin equations
$$
\sum_j a_{i,j} = p_i, \quad \sum_i a_{i,j} = q_j
$$
together with
$a_e=0$ for $e\in Z(z)$. This is a consistent linear system with rational coefficients. Gaussian elimination expresses its real affine solution space in the form 
$$
\{ u + t_1 v_1 + \dots + t_r v_r : t_1,\dots, t_r \in \mathbb{R} \},
$$
where $u,v_1,\dots, v_r \in \mathbb{Q}^E$. $z \in \Y$ can also be written
$$
z = u + t_1^0 v_1 + \dots + t_r^0 v_r.
$$
The $t_i$ can be chosen arbitrarily close to the $t_i^0$. Indeed, write $t_{i,n} := \frac{\lfloor n t_i^0 \rfloor}{n}$ for all $n$. Set $a_n := u + \sum_{l=1}^r t_{l,n}v_l \in \mathbb{Q}^E$. These points satify the margin equations and vanish on $Z(z)$.
Then,
\begin{align*}
    ||a_n -z||_{\infty} &\leq \sum_{l=1}^r |t_{l,n} - t_l^0| ||v_l||_{\infty} \\
    &\leq \frac{1}{n} \sum_{l=1}^r\|\|v_l\|\|_{\infty}.
\end{align*}
Choose $n > \frac{2}{\delta} \sum_{l=1}^r ||v_l||_{\infty}$ where $\delta = \min_{e \notin Z(z)} z_e > 0$.
Then, $||a_n - z||_{\infty} < \frac{\delta}{2}$, so $a_{n,e} >0$ for every $e \notin Z(z)$. Taking $a := a_n$ gives $a \in \mathcal{Y} \cap \mathbb{Q}^E$ and $Z(a) = Z(z)$.

By the preceding argument, and recalling that $\mathcal{Y} \cap (0,\infty)^E \neq \emptyset$, choose $z^\circ \in \mathcal{Y} \cap \mathbb{Q}^E_{>0}$. To prove \eqref{irred:ass-lattice}, fix $h\in F \cap \mathbb{Z}^E$.
For every sufficiently large multiple $N$ of a common denominator
of $z^\circ$, the tables
$$
x:=Nz^\circ,\qquad y:=Nz^\circ+h
$$
belong to $\X^N$. Irreducibility provides a switch path
from $x$ to $y$, whose increments sum to
$$
h=y-x\in\spanZ\{\xi_s:s\in\Sset_+\}.
$$
Since $h\in H \cap \mathbb{Z}^E$ was arbitrary and every switch belongs to
$H \cap \mathbb{Z}^E$, this proves \eqref{irred:ass-lattice}.

Suppose now that \eqref{irred:ass-faces} fails.
Then there exists $z\in\Y$ with $Z(z)\neq\varnothing$ such that, writing $I := Z(z)$,
for every $d\in\Dset$, if $
d_e\geq0\text{ for every }e\in I$ then $d_e=0\text{ for every }e\in I.$

Consequently, consider $x\in\X^N$ that vanishes on $Z(z)$ and $d \in \mathcal{D}$ an admissible switch direction. Then $d_e\geq0$ on $Z(z)$, hence $d_e=0$ on $Z(z)$.
Every state reachable from $x$ therefore also vanishes on $Z(z)$.

By the initial technical statement, choose $a\in\Y\cap\mathbb Q^E$
with $Z(a)=Z(z)$. Choose as well $z^\circ\in\Y\cap\mathbb Q_{>0}^E$. For arbitrarily large multiples $N$ of a common
denominator of $a$ and $z^\circ$, both $Na$ and $Nz^\circ$
belong to $\X^N$. However, $Na$ vanishes on $Z(z)$, whereas
$Nz^\circ$ is strictly positive there. Because every state reachable from $Na$ vanishes on $Z(z)$, no admissible switch
path connects $Na$ to $Nz^\circ$, contradicting irreducibility.
This proves \eqref{irred:ass-faces}.
\end{proof}

\Cref{irred:thm-irreducibility} shows that conditions \eqref{irred:ass-lattice} and \eqref{irred:ass-faces} are equivalent to irreducibility for every sufficiently large admissible $N$. We use these conditions in the remainder of this work. Excluding finitely many admissible sized has no effect on the cutoff statement.

\section{Macroscopic chain : notation, transition rates, fluid drift and entropy}
\label{sec:macro_chain_fluid_drift}

Denote by $X(t)$ the macroscopic, continuous-time Markov chain. 

For $s\in\mathcal{S}_+$ with the previously defined notation $e,f,e',f'$, the two possible directed transitions are
\[
 X\longrightarrow X+\xi_s
 \quad\text{at rate}\quad
 2\frac{X_eX_f}{N^2},
\]
and
\[
 X\longrightarrow X-\xi_s
 \quad\text{at rate}\quad
 2\frac{X_{e'}X_{f'}}{N^2}.
\]

Indeed, there are $X_e X_f$ pairs of left vertices whose matching edges have types $e,f$ and each pair can be sampled in two orders. Each ordered pair has proposal rate $N^{-2}$. A transition is omitted when its target is outside $\mathcal{X}^N$, its rate is then zero.

Each legal microscopic transition has the same rate as
its reverse, so the uniform distribution on the microscopic state space $\mathcal G^N$ is reversible.
The number of matchings corresponding to the same table $X$ is
\[
\#\{m\in\mathcal G^N:X(m)=X\}
=
\frac{
\displaystyle\prod_{i\in V_\ell}(Np_i)!\,
\displaystyle\prod_{j\in V_r}(Nq_j)!
}{
\displaystyle\prod_{e\in E}X_e!
}.
\]
To obtain this count, partition each labelled left-type block by
the right types of its images, and then assign the labelled right
vertices bijectively within each right type.
It follows that the induced reversible law of the table chain is
\begin{equation}
\label{eq:stat_law}
\pi_N(X)=
\frac{\displaystyle\prod_{e\in E}(X_e!)^{-1}}
{\displaystyle\sum_{Y\in\mathcal X^N}
 \prod_{e\in E}(Y_e!)^{-1}},
\qquad X\in\mathcal X^N.
\end{equation}
Under conditions \eqref{irred:ass-faces} and \eqref{irred:ass-lattice}, and assuming that $\mathcal{Y} \cap (0,\infty)^E \neq \emptyset$, \cref{irred:thm-irreducibility} ensures that this is the unique stationary law for all sufficiently large admissible $N$.  

Let $P_t^N$ be its transition semigroup, so that
\[
P_t^N(X,Y)=\mathbb P\bigl(X(t)=Y\mid X(0)=X\bigr),
\qquad X,Y\in\mathcal X^N,\quad t\ge0.
\]
For probability measures $\mu,\nu$ on $\mathcal X^N$, use
\[
\|\mu-\nu\|_{\mathrm{TV}}
=\sup_{A\subseteq\mathcal X^N}|\mu(A)-\nu(A)|,
\]
and define
\[
d_N(t)=
\max_{X\in\mathcal X^N}
\|P_t^N(X,\cdot)-\pi_N\|_{\mathrm{TV}},
\qquad
t_{\mathrm{mix}}^N(\varepsilon)=
\inf\{t\ge0:d_N(t)\le\varepsilon\}.
\]
These are the quantities used in Theorem \ref{thm:main}.

The generator of $X(t)$ is 

\begin{align*}
\mathcal{L}_N f(X) = \sum_{s \in \mathcal{S}} r_s(X/N)[f(X + \xi_s) - f(X)], \quad r_s(x) := 2 x_{e_s} x_{f_s},
\end{align*}

where $e_s, f_s$ are the edges consumed by the oriented switch $s$; terms with zero rate and target outside $\mathcal{X}^N$ are omitted. Applied coordinate-wise to the identity map, this gives

\begin{align*}
\mathcal{L}_N \rm Id (X) =  \frac{2}{N^2} \sum_{s \in \mathcal{S}} (X_eX_f - X_{e'}X_{f'}) \xi_s.
\end{align*}

Thus, for $x\in\mathcal{Y}$, set the drift
\[
 b(x)=2\sum_{s\in\mathcal{S}_+}
 \bigl(x_ex_f-x_{e'}x_{f'}\bigr)\xi_s.
\]

For the normalised chain $x(t)=X(t)/N$, the drift in the original time scale is $b(x)/N$, while in the accelerated time scale $t=Nu$ it is $b(x)$. 

The same formula defines $b$ on all of $\mathbb{R}^E$, and $b(x) \in F$ for every $x \in \mathbb{R}^E$.

Let the entropy 
\[
 H(x)=\sum_{e\in E}x_e\log x_e,
 \qquad 0\log0:=0,
\]
and let
\[
 y^*=\operatorname*{argmin}_{x\in\mathcal{Y}}H(x).
\]

Whenever $\mathcal{Y} \neq \emptyset$, this minimiser exists and is unique: $H$ is continuous on the compact set $\mathcal{Y}$ and strictly convex on $\mathbb{R}_+^E$. The following assumption in particular ensures that $\mathcal{Y}$ is nonempty. Thus $y^*$ minimises the negative entropy $H$, or equivalently maximises the Shannon entropy $-H$.

We impose the following non-degeneracy hypothesis.

\begin{assumption}\label{ass:interior}
$\mathcal{Y}$ contains a point positive on every edge, and the minimiser $y^*$ satisfies
\[
 y_{\min}:=\min_{e\in E}y_e^*>0.
\]
This in particular implies that $\mathcal{Y} \cap (0,\infty)^E \neq \emptyset$.
\end{assumption}

From now on, we assume that Assumptions \ref{ass:interior} and \ref{ass:MB} hold, and we assume $d := \dim F >0$. If $d=0$, $\mathcal{Y}$ and every nonempty state space consist of a single point, so the mixing time is zero.
\begin{lemma}
    Under Assumption \ref{ass:interior}, there exists $(\alpha_i), (\beta_j) \in \mathbb{R}$ such that 
    $$
    \log y_{ij}^* + 1 = \alpha_i + \beta_j.
    $$
\end{lemma}

\begin{proof}

All differences of points of $\mathcal Y$ lie in $F$, and for each $h\in F$ the points $y^*+\theta h$ belong to $\mathcal Y$ for all sufficiently small $\theta \in \mathbb{R}$.

To derive the optimality equations, fix $h\in F$ and differentiate $H(y^*+\theta h)$ at $\theta=0$. 
\[
0=\left.\frac{d}{d\theta}H(y^*+\theta h)\right|_{\theta=0}
=\sum_{(i,j)\in E}(\log y_{ij}^*+1)h_{ij}.
\]
This equality stands for all $h \in F$, thus $(\log y_{ij}^*+1)_{(i,j)\in E}\in F^\perp$.
Since $F$ is the kernel of the row and column-sum constraints,
$F^\perp$ is the span of their coefficient vectors: its elements have the form $(\alpha_i+\beta_j)_{(i,j)\in E}$. This can be also be obtained explicitly considering the Lagrangian relative to the entropy $H$ and mentioned constraints.

Thus, there exists $(\alpha_i)_{i\in V_\ell}$ and
$(\beta_j)_{j\in V_r}$ such that
\[
\log y_{ij}^*+1=\alpha_i+\beta_j.
\]

Consequently, for every $s\in\mathcal S_+$,
\begin{align}
y_e^*y_f^*=y_{e'}^*y_{f'}^*.
\label{eq:y_star_equil}
\end{align}

In particular, the definition of $b$ yields $b(y^*)=0$, which justifies calling $y^*$ an equilibrium.

\end{proof}

To specify the constant in Theorem \ref{thm:main}, set
\[
D=\operatorname{diag}(y_e^*)_{e\in E},\qquad
\langle h,k\rangle_* = h^{\mathsf T}D^{-1}k,\qquad
\|h\|_*^2=\langle h,h\rangle_*,
\]
for $h,k\in\mathbb R^E$, and, for $s\in\mathcal S_+$, set
\[
w_s=y_e^*y_f^*=y_{e'}^*y_{f'}^*.
\]
The matrix $D$ is invertible by Assumption \ref{ass:MB}. Inner products
and norms without a star are Euclidean. For $d=\dim F>0$, define
\[
\lambda_{\mathrm{eq}}
=4\min_{h\in F\setminus\{0\}}
\frac{\displaystyle\sum_{s\in\mathcal S_+}
w_s\langle D^{-1}h,\xi_s\rangle^2}
{\|h\|_*^2},
\qquad
\kappa_*:=\lambda_{\mathrm{eq}}/2.
\]
Under condition \eqref{irred:ass-lattice} and Assumption \ref{ass:interior}, this constant is strictly positive. Indeed, if the numerator vanishes, then $D^{-1}h$ is orthogonal to every $\xi_s$, and hence to $F$. For $h\in F$ this gives $\|h\|_*^2=\langle D^{-1}h,h\rangle=0$, so $h=0$. Compactness of the unit sphere of $F$ for $\|\cdot\|_*$ then makes the minimum positive. 

\section{Intuition}
\label{sec:intuition}

This section outlines and explains the strategy for proving the upper bound on the mixing time, culminating in \cref{prop:upper}.

The worst-case total variation distance to stationarity at time $t$ is bounded by the largest total variation distance between the laws of two copies of the chain started from arbitrary initial states and observed at time $t$. For each pair of initial states, this distance is itself bounded by the probability that the two coupled chains differ at time $t$.

We therefore consider two copies $X,Y$ of the constrained macroscopic chain, started from different initial conditions, and introduce a uniform coupling, which we first run until time $T_N$. At time $T_N$, both chains are very likely to lie in the ball of radius $R\sqrt{N}$ centered at $Ny^*$ with respect to $\|\cdot\|_*$. This is established by decomposing the deviation from equilibrium into a deterministic contribution and a stochastic fluctuation;

$$
\frac{X(Nu)}{N} - y^*
= \left( \phi_u(\frac{X(0)}{N}) - y^* \right)
+ \left( \frac{X(Nu)}{N} - \phi_u(\frac{X(0)}{N}) \right).
$$
Here $\phi_u(z)$ is the fluid limit of the accelerated and rescaled chain $X(Nu)/N$ started at $z$.

The deterministic contribution is controlled using the exponential decay of the entropy and the largest eigenvalue of the linearized drift (\cref{sec:fluid_solution,sec:sharp_det_rate}).

In particular, for $z$ in a sufficiently small neighborhood of $y^*$,
$$
\norm{\phi_u(z)-y^*}\le 2\norm{z-y^*}e^{-\kappa_*u}.
$$

This gives a heuristic for the mixing time: initially, $\norm{z-y^*}=O(1)$, so $N\norm{\phi_u(z)-y^*}$ reaches the $\sqrt{N}$ scale around the time determined by
\[
N e^{-\kappa_*t/N} \sim \sqrt{N},
\qquad\text{that is,}\qquad
T_N \sim \frac{N}{2\kappa_*}\log N.
\]

The stochastic fluctuation is controlled by local estimates that hold in a neighbourhood of equilibrium. In particular, we control the distance between the chain and its fluid limit. Moreover, once either chain enters this neighbourhood, it remains there with high probability over the time interval considered, and we specify a time at which this entrance occurs (\cref{sec:fluct}).

After time $T_N$, the distance between the chains is controlled using the explicit uniform coupling (\cref{sec:upper}), together with a contraction estimate (\cref{sec:bbl}) that we adapt from \cite{barbour2026convergence}.

\section{Fluid solution }
\label{sec:fluid_solution}

As later shown in \cref{sec:fluct}, the time- and space-rescaled process $t\to X(tN)/N$ admits a deterministic, so-called fluid limit with dynamics characterized by $\dot z=b(z)$. Here we establish its exponential convergence to the maximum entropy solution $y^*$.

\begin{proposition}
    Consider the ordinary differential equation
\begin{align}
 \dot z(t)=b(z(t)),\qquad z(0)=z_0\in\mathcal{Y},
\label{eq:ODE}
\end{align}
where $b$ is the previously defined drift.
It has a unique global solution on $\mathcal{Y}$. Its solution will be denoted as $\phi_{t}(z_0)$.
\label{prop:ODE}
\end{proposition}

A preliminary step in the proof of this proposition is to show that any solution with non-negative initial coordinates remains non-negative for all subsequent times, yielding the following lemma.

\begin{lemma}
Let $z$ be the solution of the ordinary differential equation \eqref{eq:ODE}. Then,
\[
z(0) \in \mathbb{R}_+^E \implies z(t) \in \mathbb{R}_+^E \quad \text{for all t in its maximal existence interval},
\]
where 
\[
\mathbb{R}_+^E := \{ z \in \mathbb{R}^E : z_e \geq 0, \forall e \in E \}.
\]
\label{lemma:positivity_orthant}
\end{lemma}

\begin{proof}
Consider the following perturbed equation for $z^{\varepsilon}$ :
\[
\dot{z}^{\varepsilon}(t) = b(z^{\varepsilon}(t)) + \varepsilon \1, \quad z^{\varepsilon}(0) = z_0 + \varepsilon \1.
\]

To prove that every coordinate of $z^{\varepsilon}(t)$ remains strictly positive assume otherwise and define the first boundary-hitting time of a coordinate of $z^{\varepsilon}$, which is then finite
\[
\tau_{\varepsilon} = \inf\{t > 0 : \min_{a \in E} z_a^{\varepsilon}(t) = 0 \}.
\]
Since all coordinate of $z^{\varepsilon}(0)$ are strictly positive, $\tau_{\varepsilon} > 0$. Choose $a \in E$ such that 
\[
z_a^{\varepsilon}(\tau_{\varepsilon}) = 0.
\]

Then, $z_a^{\varepsilon}(t) > 0$ for $t < \tau_{\varepsilon}$. Therefore,
\[
\dot{z}_a^{\varepsilon}(\tau_{\varepsilon}) \leq 0.
\]

On the other hand,
\[
    \dot{z}_a^{\varepsilon}(\tau_{\varepsilon}) = b(z^{\varepsilon}(\tau_{\varepsilon}))_a + \varepsilon \geq \varepsilon > 0,
\]
because $b(z^{\varepsilon}(\tau_{\varepsilon}))_a$ is a sum of nonnegative terms. Indeed, since $z_a^{\varepsilon}(\tau_{\varepsilon})=0$, all terms corresponding to a decrease in the $a$-th coordinate vanish.
This is a contradiction. Hence,
\[
z^{\varepsilon}(t) \in ]0,\infty[^E.
\]

While $z^{\varepsilon}$ is positive, $\sum_{e} z^{\varepsilon}_e(t) = \sum_e z_{0,e} + \varepsilon |E| (1+t)$. This bounds every coordinate on finite intervals.
Finally, by continuous dependence on initial conditions and parameters,

\[
\lim\limits_{\varepsilon \to 0  }z^{\varepsilon}(t) = z(t) \text{ uniformly on compact time intervals within the existence interval of $z$.}
\]

Since $z^{\varepsilon}(t)$ has non-negative coordinates, its limit does as well so
\[
z(t) \in \mathbb{R}_+^E.
\]

\end{proof}

\begin{proof}[Proof of \cref{prop:ODE}]

Since $b$ is polynomial on $\mathbb{R}^E$, it is locally Lipschitz on $\mathbb{R}^E$. Therefore, the ordinary Cauchy-Lipschitz theorem applies and there exists a unique maximal solution defined on some interval $[0,T_{\max}[$ and valued in $\mathbb{R}^E$. 

Moreover, $b(z) \in F$ for any $z \in \mathbb{R}^E$, writing
$$
z(t) = z_0 + \int_{0}^t b(z(u)) du
$$
yields $z(t) \in z_0 + F$ for every $t \in [0,T_{\max}[$.  

Additionally, by \cref{lemma:positivity_orthant}, $z(t) \in \mathbb{R}_+^E$ for every $t \in [0,T_{\max}[$. Consequently, 

\[
z(t)\in (z_0+F)\cap\mathbb{R}_+^E\subseteq\mathcal{Y}
\qquad\text{for every }t\in[0,T_{\max}[.
\]

Since $\mathcal{Y}$ is compact, the maximal trajectory remains in a bounded compact set of $\mathbb{R}^E$. 

Hence, by the continuation theorem for ordinary differential equations, $T_{\max} = \infty$, and \cref{eq:ODE} has a unique global solution in $\mathcal{Y}$.
\end{proof}

For $a,b\ge0$, define
\[
 \Theta(a,b)=
 \begin{cases}
 (a-b)(\log a-\log b),&a,b>0,\\
 0,&a=b=0,\\
 +\infty,&\text{exactly one of }a,b\text{ is }0.
 \end{cases}
\]
This is a non-negative lower semicontinuous function. Define the entropy dissipation
\[
 \mathcal D(x)=2\sum_{s\in\mathcal{S}_+}
 \Theta(x_ex_f,x_{e'}x_{f'}).
\]

Differentiating the entropy dissipation requires strict positivity of all coordinates of the fluid trajectory at every positive time ; a refinement of \cref{lemma:positivity_orthant} for any initial condition holds.

\begin{lemma}\label{lem:positive}
For every $z_0\in\mathcal{Y}$, the solution of \eqref{eq:ODE} satisfies $z_e(u)>0$ for every $e\in E$ and every $u>0$.
\label{lemma:inst_pos}
\end{lemma}

The proof of \cref{lemma:inst_pos} requires defining switch-closed sets.

\begin{definition}
For $A\subseteq E$, call $A$ switch-closed if it is closed under both orientations of every $4$-cycle: for every $s\in\mathcal{S}_+$ involving the $4$-cycle forming edges $e,f,e',f'$,
\[
 e,f\in A\Longrightarrow e',f'\in A,
 \qquad
 e',f'\in A\Longrightarrow e,f\in A.
\]
\end{definition}

\begin{lemma}\label{lem:support}
Under conditions \eqref{irred:ass-faces} and \eqref{irred:ass-lattice} and Assumption \ref{ass:interior}, let $x\in\mathcal{Y}$ and assume $A\subseteq E$ to be switch-closed and that all non-zero weighted edges of $x$ are in $A$, that is $\operatorname{supp}(x) \subset A$. Then $A=E$.
\label{lemma:no_0_edge}
\end{lemma}

\begin{proof}

Let $A_0=\operatorname{supp}(x)$, and define
\[
\mathcal Y_{A_0}
:=\{z\in\mathcal Y:z_e=0\text{ for every }e\in E\setminus A_0\}.
\]

$x$ is strictly positive on every edge of $A_0$, so there is a small relative neighborhood of $x$ in $\mathcal Y_{A_0}$ in which all coordinates indexed by $A_0$ remain strictly positive. Choose an element $z^0\in\mathcal Y_{A_0}\cap\mathbb Q^E$ in this neighborhood, which is possible since the margin constraints are rational. By construction, $z^0$ has support $A_0$. 

By Assumption~\ref{ass:interior}, $\mathcal{Y}$ also contains a rational point $z^\circ$ strictly positive on every edge. 

Choose sufficiently large common admissible $N$ such that $Nz^0,Nz^\circ\in\mathcal{X}^N$.

By \cref{irred:thm-irreducibility}, the chain is irreducible for such a sufficiently large $N$, so there is a non-negative switch path from $Nz^0$ to $Nz^\circ$. Because the initial support of $z^0$ is contained in $A$ and $A$ is switch-closed, induction along the path shows that the support of every intermediate table is contained in $A$: every legal move consumes two positive entries in $A$, and therefore creates only entries in $A$. Finally, the endpoint $Nz^\circ$ is positive on all of $E$, so all edges had non-zeros weights initially, and its support is contained in $A$, so $A=E$.
\end{proof}

\Cref{lemma:no_0_edge} allows extending properties true on a switch-closed set to the entire space.

\begin{proof}[Proof of \cref{lemma:inst_pos}]
Fix $z_0\in\mathcal Y$, and let $z$ be the solution of \cref{eq:ODE} with initial condition $z(0)=z_0$. By the previously established \cref{lemma:positivity_orthant},
\[
z\in C^1([0,\infty),\mathbb R^E),
\qquad
z(u)\in\mathcal Y\subseteq\mathbb R_+^E
\quad\text{for every }u\ge0.
\]

For each $a\in E$, the coordinate equation is therefore
\[
\dot z_a(u)
=
\sum_{\substack{s\in\mathcal S\\(\xi_s)_a=1}}
2z_{e_s}(u)z_{f_s}(u)
-
\sum_{\substack{s\in\mathcal S\\(\xi_s)_a=-1}}
2z_{e_s}(u)z_{f_s}(u),
\]
where $s$ consumes edges $e_s, f_s$ and produces $e'_s,f'_s$.

Fix an arbitrary $u_0>0$ and define
\[
A:=\operatorname{supp}z(u_0)
=\{a\in E:z_a(u_0)>0\}.
\]
We claim that $A$ is switch-closed.

First, consider any $a\in E\setminus A$. Then $z_a(u_0)=0$. Since $z_a$ is nonnegative on $[0,\infty)$ and $u_0>0$, the function $z_a$ attains a local minimum at $u_0$. Its differentiability implies
\[
\dot z_a(u_0)=0.
\]

If $(\xi_s)_a=-1$, then $a$ is one of the consumed coordinates
$e_s,f_s$. Since $z_a(u_0)=0$, the corresponding loss term
vanishes. Evaluating the coordinate equation at $u_0$ consequently
gives
\[
0=\dot z_a(u_0)
=
\sum_{\substack{s\in\mathcal S\\(\xi_s)_a=1}}
2z_{e_s}(u_0)z_{f_s}(u_0).
\]
Every summand is nonnegative. Thus, for every directed switch
that produces $a$,
\[
z_{e_s}(u_0)z_{f_s}(u_0)=0.
\]

Now let $s\in\mathcal S$ be any directed switch such that
$e_s,f_s\in A$. By the definition of $A$,
\[
z_{e_s}(u_0)z_{f_s}(u_0)>0.
\]
If either produced coordinate $e'_s, f'_s$ belonged to $E\setminus A$,
the preceding conclusion for $a$ applied to that coordinate would force
$z_{e_s}(u_0)z_{f_s}(u_0)$ to be zero. Contradiction. Hence
\[
e_s,f_s\in A
\quad\Longrightarrow\quad
e'_s,f'_s\in A.
\]

This proves that $A$ is
switch-closed.

Finally, $z(u_0)\in\mathcal Y$ and
$\operatorname{supp}z(u_0)=A$. Lemma \ref{lemma:no_0_edge} therefore applies to $z(u_0)$ and the switch-closed set $A$, and gives
$A=E$. Consequently,
\[
z_e(u_0)>0\qquad\text{for every }e\in E.
\]
Since $u_0>0$ was arbitrary, the conclusion holds for every
positive time.
\end{proof}

For every $z_0$ and every $t>0$, Lemma~\ref{lem:positive} permits differentiation of $H$ which yields the following identity
\begin{equation}
\begin{aligned}
 \frac{d}{du}H(z(u))
 &=\langle \log z(u)+\1,b(z(u)) \rangle\\
 &=2\sum_{s\in\mathcal{S}_+}
 \bigl(z_ez_f-z_{e'}z_{f'}\bigr)
 \log\!\left(\frac{z_{e'}z_{f'}}{z_ez_f}\right)\\
 &=-\mathcal D(z(u)).
\end{aligned}
\label{eq:DE_H_D}
\end{equation}

\begin{lemma}\label{lem:uniquezero}
For $x\in \mathcal{Y}$, one has $\mathcal D(x)=0$ if and only if $x=y^*$.
\label{lemma:unique_zero_entropy}
\end{lemma}
\begin{proof}
If $\mathcal D(x)=0$, as $\mathcal{D}(x)$ is the sum of non-negative terms, then for every switch
\begin{align}
 x_ex_f=x_{e'}x_{f'}.
 \label{eq:switch_eq}
\end{align}
In particular, the support of $x$ is switch-closed: positivity of $x_e$ and $x_f$ implies positivity of $x_{e'}$ and $x_{f'}$.

Thus Lemma~\ref{lem:support} applies and gives $x_e>0$ for all $e \in E$. Taking logarithms in \eqref{eq:switch_eq},
\[
 \langle \log x, \xi_s \rangle =0\qquad\forall s\in\mathcal{S}_+.
\]
The switch increments $\xi_s$ span $F$ by the real-spanning consequence of condition \eqref{irred:ass-lattice}. Hence $\log x\in F^\perp$. Since $\1\in F^\perp$, also $\nabla H(x)=\log x+\1\in F^\perp$. This first-order optimality condition implies that $x$ minimizes $H$. Strict convexity of $H$ yields uniqueness of the minimizer and thus $x=y^*$. The converse follows from \eqref{eq:y_star_equil}.
\end{proof}

\begin{lemma}\label{lem:EDI}
There exists $\lambda_{\rm dissip}>0$, depending only on $G,p,q$, such that
\begin{align}
 \mathcal D(x)\ge \lambda_{\rm dissip}\bigl(H(x)-H(y^*)\bigr)
 \qquad\forall x\in\mathcal{Y}.
\label{eq:global_entropy_dissipation_inequality}
\end{align}
\end{lemma}
\begin{proof}

First consider a neighborhood of $y^*$. Decompose $x_{\varepsilon} \in \mathcal{Y}$ as
$$
x_{\varepsilon} = y^* + \varepsilon g, \quad g \in F, \quad \norm{g} = 1,
$$
with $\varepsilon > 0$. The Taylor remainders below are uniform over this compact unit sphere.

Let $D=\operatorname{diag}(y_e^*)$ and write $\delta=D^{-1} g$. For a switch $s \in \mathcal{S}$, let
\[
    a_s(\delta):=\delta_e+\delta_f-\delta_{e'}-\delta_{f'},
    \quad
    \text{and recall }
 w_s:=y_e^*y_f^*=y_{e'}^*y_{f'}^*.
\]
A Taylor expansion at the strictly positive point $y^*$ gives

$$
H(x_{\varepsilon}) - H(y^*) = \frac{\varepsilon^2}{2}\sum_{e\in E}\frac{g_e^2}{y_e^*}+O(|\varepsilon|^3).
$$

Indeed,
\begin{align*}
    H(y^* + \varepsilon g) - H(y^*) = \varepsilon \sum_{e\in E} (\log y_e^* + 1) g_e + \frac{\varepsilon^2}{2} \sum_{e \in E} \frac{g_e^2}{y^*_e} - \frac{\varepsilon^3}{6} \sum_{e \in E} \frac{g_e^3}{(y_e^* + \theta_e\varepsilon g_e)^2}, \quad 0 < \theta_e < 1,
\end{align*}

and the linear term vanishes on $F$ as
\begin{align*}
     \sum_{(i,j) \in E} (\log y^*_{ij} + 1) g_{ij} 
    &=  \sum_{(i,j) \in E} (\alpha_i + \beta_j) g_{ij} \\
    &=  \sum_{i \in V_\ell} \alpha_i \sum_{j \sim i} g_{ij} + \sum_{j \in V_r} \beta_j \sum_{i \sim j} g_{ij} \\
    &= 0.
\end{align*}

We also have, by a similar expansion,
\begin{align}
 \mathcal D(y^*+\varepsilon g)
 =2 \varepsilon^2 \sum_{s\in\mathcal{S}_+}w_s a_s(\delta)^2+O(|\varepsilon|^3).
 \label{eq:quad_form_entr_diss}
\end{align}
The quadratic form in \eqref{eq:quad_form_entr_diss} is positive definite on $F$. Indeed, if every $a_s(\delta)=0$, then $\delta \in F^{\perp}$, while $D\delta=g\in F$; consequently
\[
 0=\langle \delta, D\delta \rangle
   =\sum_e\frac{g_e^2}{y_e^*},
\]
so $g=0$.

Then, 
\begin{align*}
\inf_{\delta \neq 0, D \delta \in F} \lim_{\varepsilon \to 0} \frac{\mathcal{D}(x_{\varepsilon})}{H(x_{\varepsilon}) - H(y^*)} &= 4 \inf_{\delta \neq 0, D \delta \in F} \frac{\sum_{s \in \mathcal{S_+}} w_s a_s(\delta)^2}{\sum_{e \in E} \delta_e^2 y^*_e} \\
&= 4 \inf_{g \in F \setminus \{0\}} \frac{\sum_{s \in \mathcal{S}} w_s \langle D^{-1}g,\xi_s \rangle^2}{\langle g,D^{-1}g \rangle} \\
&= 4 \inf_{g \in F \setminus \{0\}} \frac{\sum_{s \in \mathcal{S}} w_s \langle D^{-1}g,\xi_s \rangle^2}{\norm{g}^2}.
\end{align*}

Recall from \cref{sec:macro_chain_fluid_drift} that 
\begin{align}
\lambda_{\rm eq} := 4 \inf_{g \in F \setminus \{0\}} \frac{\sum_{s \in \mathcal{S}_+} w_s \langle D^{-1}g,\xi_s \rangle^2}{\norm{g}^2}.
\label{eq:def_lambda_eq}
\end{align}

The infimum is strictly positive by the positive definiteness just proved and compactness of the unit sphere. This is precisely the constant appearing in \cref{thm:main}.

Let \(U=\{x\in\mathcal Y:\|x-y^*\|_2<r\}\), where \(r>0\)
is chosen small enough so that 
\[
  \mathcal D(x)\ge \frac{\lambda_{\rm eq}}{2}
  \bigl(H(x)-H(y^*)\bigr),\qquad x\in U.
\]

Set \(K=\mathcal Y\setminus U\). Since \(U\) is relatively open in
the compact set \(\mathcal Y\), the set \(K\) is compact. if $K$ is empty, the local bound proves the lemma with $\lambda_{\rm dissip} = \lambda_{eq}/2$. Otherwise, the function
\(H-H(y^*)\) is continuous, so
\[
  0<M:=\max_{x\in K}\bigl(H(x)-H(y^*)\bigr)<\infty.
\]
Moreover, \(\mathcal D\) is lower semicontinuous, and hence attains its
minimum on \(K\):
\[
  m:=\min \left\{1, \min_{x\in K}\mathcal D(x) \right\}.
\]
Thus lower bound is strictly positive. Indeed, if \(m=0\), then there
would exist \(x_0\in K\) such that \(\mathcal D(x_0)=0\); by \cref{lem:uniquezero}, this would imply \(x_0=y^*\), contradicting
\(y^*\notin K\). Thus \(m>0\), and for every \(x\in K\),
\[
  \mathcal D(x)\ge m
  \ge \frac{m}{M}\bigl(H(x)-H(y^*)\bigr).
\]
Taking
\[
  \lambda_{\rm dissip}=\min\left\{\frac{\lambda_{\mathrm{eq}}}{2},\frac{m}{M}\right\}
\]
proves equation \eqref{eq:global_entropy_dissipation_inequality} on all of \(\mathcal Y\).

\end{proof}


\begin{proposition}[Exponential decay of the entropy]\label{prop:fluid}
Let $z(t)$ with initial condition $z_0$ solve equation \eqref{eq:ODE}. Then
\begin{align}
 H(z(t))-H(y^*)
 \le e^{-\lambda_{\rm dissip} t}\bigl(H(z_0)-H(y^*)\bigr),
 \qquad \forall t\ge0,
 \label{eq:uniform_conv_fluid_flow}
\end{align}
uniformly in $z_0\in\mathcal{Y}$.
\end{proposition}
\begin{proof}
For $t>0$, we combine \cref{lem:EDI} and equation \eqref{eq:DE_H_D}. 
\begin{align*}
    \frac{d}{dt} [H(z(t)) - H(y^*)] = - \mathcal{D}(z(t)) \leq -\lambda_{\rm dissip}(H(z(t)) - H(y^*)).
\end{align*}
Apply Gronwall's inequality on $[\varepsilon,t]$ and let $\varepsilon$ go to $0$. Use continuity of $H(z(\varepsilon))$, to get the result.

The estimate extends to $t=0$ by continuity.
\end{proof}

\section{The sharp deterministic rate}
\label{sec:sharp_det_rate}

This section quantifies the exponential convergence of \(\phi_u(z)\) to \(y^*\) for initial conditions \(z\) in a neighborhood of \(y^*\). The convergence rate is governed by the largest eigenvalue of the linearized drift \(Db(y^*)|_F\). 

Recall 
\[
\bigl(\mathrm{D}b(y^*)|_F\bigr)h
=
\left.\frac{\mathrm{d}}{\mathrm{d}\varepsilon}
b(y^*+\varepsilon h)\right|_{\varepsilon=0},
\qquad h\in F.
\]

\begin{lemma}\label{lem:spectral}
The operator $A:=Db(y^*)|_F$ is self-adjoint in $\ip\cdot\cdot$ and
strictly negative definite. Its largest eigenvalue is denoted $-\kappa_*$,
with $\kappa_* > 0$.
\end{lemma}

\begin{proof}

Fix $h\in F$ and set
$$
\delta:=D^{-1}h.
$$
For $s\in\mathcal{S}_+$, the contribution of the pair $\{s,\bar s\}$ to the drift $b$ is
$$
\big(r_s(x)-r_{\bar s}(x)\big)\xi_s, \quad \text{where } r_s(x)=2x_ex_f.
$$

Since $h_e=y_e^*\delta_e$, differentiation at $y^*$ gives
$$
Dr_s(y^*)|_F h
=2\big(h_e y_f^*+y_e^*h_f\big)
=2w_s(\delta_e+\delta_f),
$$
and similarly
$$
Dr_{\bar s}(y^*)|_F h
=2w_s(\delta_{e'}+\delta_{f'}).
$$
Hence
$$
\begin{aligned}
Ah = Db(y^*)|_F h 
&=\sum_{s\in\mathcal{S}_+}
2w_s\big(\delta_e+\delta_f-\delta_{e'}-\delta_{f'}\big)\xi_s\\
&=-2\sum_{s\in\mathcal{S}_+}w_s
\langle\delta,\xi_s\rangle\xi_s \\
&= -2\sum_{s\in\mathcal{S}_+}w_s
\langle D^{-1}h,\xi_s\rangle\xi_s.
\end{aligned}
$$
For $h,k\in F$ it gives
\[
 \ip k{Ah}=-2\sum_{s\in S_+}w_s
 \langle D^{-1}h,\xi_s\rangle
 \langle D^{-1}k,\xi_s\rangle.
\]

The right-hand side is symmetric so $\langle h,Ak \rangle_* = \langle Ah, k \rangle_*$. The operator A is thus self-adjoint.

For $h=k\neq 0$,
$$
\langle h, Ah \rangle_* = -2\sum_{s\in S_+} w_s \langle D^{-1}h,\xi_s\rangle^2 < 0,
$$
so $A$ is strictly negative definite.

By the finite-dimensional spectral theorem, the largest eigenvalue is then
$$
\max_{h \in F \setminus \{0\}}\frac{\ip h{Ah}}{\norm h^2}:=-\kappa_* = -\lambda_{\mathrm{eq}}/2,
$$
where $\lambda_{\rm eq}$ had already been defined in equation \eqref{eq:def_lambda_eq}.

The following inequality thus holds for every $h \in F$,
\begin{align}
\left\langle D^{-1}h,Db(y^*)|_Fh\right\rangle
\le -\kappa_*\|h\|_*^2. 
\label{eq:lemma_eig_self_adj}
\end{align}

\end{proof}

\begin{lemma}
\label{lemma:uniform_local_one_sided_contraction}
There exist $\rho>0$ and $\gamma>0$ such that, whenever
$x,y\in\mathcal{Y}$ satisfy
$$
\|x-y^*\|_*\le\rho,
\qquad
\|y-y^*\|_*\le\rho,
$$
one has
$$
\left\langle x-y,b(x)-b(y)\right\rangle_* := \left\langle D^{-1}(x-y),b(x)-b(y)\right\rangle
\le -\gamma\|x-y\|_*^2.
$$

The radius $\rho$ may be chosen small enough that, in addition,
$$
x_e\ge \frac12 y_e^*
\qquad\hbox{for every }e\in E,
$$
whenever $\|x-y^*\|_*\le\rho$.
\end{lemma}

\begin{proof}
The map $Db$ is continuous because $b$ is polynomial. By \eqref{eq:lemma_eig_self_adj} from \cref{lem:spectral}, and by
continuity, there exists $\rho>0$ such that, for every
$z\in\mathcal{Y}$ with $\|z-y^*\|_*\le\rho$ and every $h\in F$,
$$
\left\langle D^{-1}h,Db|_F(z)h\right\rangle
\le -\frac{\kappa_*}{2}\|h\|_*^2.
$$

Indeed, $\norm{Db|_F(y^*) - Db|_F(z)}$, where the norm denotes the operator norm on $F$ induced by $\|\cdot\|_*$, can be rendered arbitrarily small by continuity.

The ball for $\|\cdot\|_*$ is convex.  Thus, if $x$ and $y$ lie in that ball,
then the segment $y+\theta(x-y)$ also lies in the ball.  Since $x-y\in F$, we can apply the preceding uniform bound \eqref{eq:lemma_eig_self_adj} from \cref{lem:spectral}, on $Db$ along this segment,
$$
\begin{aligned}
&\left\langle D^{-1}(x-y),b(x)-b(y)\right\rangle\\
&\quad=\int_0^1
\left\langle D^{-1}(x-y),
Db|_F\big(y+\theta(x-y)\big)(x-y)\right\rangle\,d\theta\\
&\quad\le -\frac{\kappa_*}{2}\|x-y\|_*^2.
\end{aligned}
$$
Take $\gamma=\kappa_*/2$.  Finally as,
$$
\|x-y^*\|_*^2 = \sum_{a \in E} \frac{|x_a-y_a^*|^2}{y_a^*} \geq \frac{|x_e-y_e^*|^2}{y_e^*},
$$
we get
$$
|x_e-y_e^*|\le \sqrt{y_e^*}\,\|x-y^*\|_*.
$$

Knowing 
$$
\|x-y^*\|_*\le\rho,
\qquad
\|y-y^*\|_*\le\rho,
$$
after decreasing $\rho$ so that
$$
\rho\le\frac12\sqrt{y_{\min}},
$$
we obtain $x_e\ge y_e^*/2$ for every $e \in E$.
\end{proof}

Recall $\phi_u(z)$ to be the fluid solution from \cref{prop:ODE} starting from initial condition $z$.

\begin{proposition}\label{prop:sharp_decay}

Let $\rho,\gamma$ be the constants defined by \cref{lemma:uniform_local_one_sided_contraction}. There exists $0 < \delta < \rho/4$ such that the following statements hold.

For $\norm{z-y^*}\le\delta$,
\begin{equation}\label{eq:sharp-decay}
 \norm{\phi_u(z)-y^*}\le 2\norm{z-y^*}e^{-\kappa_*u}, \qquad \forall u\ge0.
\end{equation}
There also exist a relative interior point $z^0\in\Y$, $\norm{z^0-y^*}<\delta/2$,
and a fixed $\theta>0$ such that
\begin{equation}\label{eq:slow}
 \norm{\phi_u(z^0)-y^*}\ge (\theta/2)e^{-\kappa_*u}
 ,\qquad \forall u\ge0.
\end{equation}
For any two initial points $z,z'$ in the $\delta$-ball,
\begin{equation}\label{eq:flow-stability}
 \norm{\phi_u(z)-\phi_u(z')}
 \le e^{-\gamma u}\norm{z-z'},
\end{equation}
where $\gamma$ is as defined in \cref{lemma:uniform_local_one_sided_contraction}.
\end{proposition}

\begin{proof}
First, a trajectory starting in the $\delta$-ball cannot leave that ball. 
Let $h(u) := \phi_u(z) - y^*$. Note that $\norm{h(0)} \leq \delta < \rho$. 
Let 
$$
\tau = \inf \{ u \geq 0 : \norm{\phi_u(z) - y^*} \geq \rho \}.
$$
While the trajectory is in the $\rho$-ball, that is for $t < \tau$, since $b(y^*) =0$,
\begin{align*}
    \frac{d}{du} \norm{h(u)}^2 &= 2 \langle h(u), b(y^* + h(u)) - b(y^*) \rangle_* \\
    & \leq -2 \gamma \norm{h(u)}^2 \text{ by  \cref{lemma:uniform_local_one_sided_contraction}},
\end{align*}
and
$$
\norm{h(u)}^2 \leq e^{-2 \gamma u} \norm{h(0)}^2 \leq \delta^2.
$$

If $\tau < \infty$, continuity would give both $\norm{h(\tau}) = \rho$ and $\norm{h(\tau)} \leq \delta < \rho$, contradiction. Thus $\tau = \infty$, and the trajectory stays in the $\delta$-ball. 

Taylor's theorem, on the finite-dimensional space $F$, for $\norm h \leq \rho$, gives
\begin{equation}\label{eq:remainder}
 b(y^*+h)=Ah+R(h),\qquad \norm{R(h)}\le C_R\norm h^2,
\end{equation}
because $b$ is polynomial and its second derivatives are bounded on this
compact ball. 

Fix, once and for all,
\begin{equation*}\label{eq:delta}
C_R\delta\le\kappa_*/2.
\end{equation*}

If $h(0) = 0$, the upper bound is immediate. Otherwise uniqueness prevents the trajectory form reaching $y^*$ in finite time, so $r(u) := \norm{h(u)} > 0$. Differentiating yields 
\[
 r'(u)=\frac{\ip{h(u)}{Ah(u)+R(h(u))}}{r(u)}.
\]
By \eqref{eq:lemma_eig_self_adj} from \cref{lem:spectral}, if $h(u)$ is nonzero, $\langle h(u), Ah(u) \rangle_* \leq -\kappa_* r(u)^2$. 
By \eqref{eq:remainder} and Cauchy-Schwarz inequality, $\langle h, R(h) \rangle_* \leq \norm{h} \norm{R(h)} \leq C_R r(u)^3$.

Thus, 
$$
r'(u) \leq -\kappa_* r(u) + C_R r(u)^2.
$$

Let $v(u)=e^{\kappa_*u}r(u)$, then
$$
v'(u) = e^{\kappa_* u} (r'(u) + \kappa_* r(u)) \leq C_R e^{-\kappa_* u} v(u)^2.
$$
Dividing by $v(u)^2$ yields
$$
\frac{d}{du}\left( \frac{1}{v(u)} \right) \geq - C_R e^{-\kappa_* u}.
$$
Integrating from $0$ to $u$,
$$
\frac{1}{v(u)} \geq \frac{1}{r(0)} - \frac{C_R}{\kappa_*} (1-e^{-\kappa_* u}).
$$
Then,
$$
r(u) \leq \frac{r(0)e^{-\kappa_* u}}{1 - \frac{C_R r(0)}{\kappa_*}(1-e^{-\kappa_* u})}.
$$

$\delta$ is such that $C_r \delta \leq \frac{\kappa_*}{2}$ and $r(0) \leq \delta$, so
$$
r(u) \leq 2 r(0) e^{-\kappa_* u},
$$ 
which is exactly \eqref{eq:sharp-decay}.

Choose $v\in F$ with $\norm v=1$ and $Av=-\kappa_*v$.
Take $\theta>0$ so small that $z^0=y^*+\theta v$ is positive in every
coordinate, $\theta<\delta/2$, and $4C_R\theta/\kappa_*\le1/2$.

Let $g(u):=\ip v{\phi_u(z^0)-y^*}$. Note that $g(0) = \theta$. Let $f(u) := \phi_u(z^0) - y^*$. Then,

\begin{align*}
    g'(u) &= \langle v, Af(u) \rangle_* + \langle v, R(f(u)) \rangle_* \\
    &= \langle Av, f(u) \rangle_* + \langle v, R(f(u))\rangle_* \text{ because $A$ is self-adjoint (\cref{lem:spectral})} \\
    &= -\kappa_* \langle v, f(u) \rangle_* + \langle v, R(f(u)) \rangle_* \\
    &= -\kappa_* g(u) + \langle v, R(f(u)) \rangle_*.
\end{align*}

Multiplying by the integrating factor and integrating yields
\[
 e^{\kappa_*u}g(u) - \theta =
 \int_0^u e^{\kappa_*s}\ip v{R(f(s))}\,ds.
\]

By \eqref{eq:remainder} and Cauchy--Schwarz inequality, 
$$
|\langle v, R(f(s)) \rangle| \leq \norm{v} \norm{R(f(s))} \leq C_R \norm{f(s)}^2.
$$

Recall that by \eqref{eq:sharp-decay}, $\norm{f(s)} \leq 2 \theta e^{-\kappa_* s}$.

Then the absolute value of the integral is at most
\[
 4C_R\theta^2\int_0^u e^{-\kappa_*s}\,ds
 \le 4C_R\theta^2/\kappa_*\le\theta/2.
\]
Thus $g(u)\ge(\theta/2)e^{-\kappa_*u}$ and Cauchy-Schwarz proves
\eqref{eq:slow}. 

Finally let $\Delta(u) = \phi_u(z) - \phi_u(z')$. Both trajectories in \eqref{eq:flow-stability} stay in the local ball.

\begin{align*}
\frac{d}{du} \norm{\Delta(u)}^2 &= 2 \langle \Delta(u), b(\phi_u(z)) - b(\phi_u(z')) \rangle_* \\
& \leq -2\gamma \norm{\Delta(u)}^2 \text{ by \cref{lemma:uniform_local_one_sided_contraction}}.
\end{align*}

Thus,
$$
\norm{\phi_u(z) - \phi_u(z')} \leq e^{-\gamma u} \norm{z-z'}.
$$
\end{proof}

\section{Fluctuations on the logarithmic time scale}
\label{sec:fluct}

Throughout this section, $X(t)$ is the macroscopic
chain in the original time scale, and let
\[
x_N(u):=\frac{X(Nu)}N,\qquad
z_N(u):=\phi_u(x_N(0)).
\]
$x_N$ denotes the accelerated density process, whereas $z_N$ denotes the fluid trajectory with the same initial condition $x_N(0) = z_N(0)=x$. 

Define the stopping times
\begin{equation}
     \sigma:=\inf\{u\ge0:\norm{x_N(u)-y^*}\ge\rho\}, \quad
     \sigma_X := \inf\{t\geq 0 : \norm{X(t)/N - y^*} \geq \rho \}
     \label{eq:def_sigma}.
\end{equation}
Note that $\sigma = \sigma_X / N$. Unless otherwise specified, $\rho,\gamma$ are from \cref{lemma:uniform_local_one_sided_contraction} and $\delta$ is chosen as in \cref{prop:sharp_decay}.

We will often refer to the $\delta$-ball centered at $y^*$ in what follows. It is defined as the set  $\{ z \in \mathbb{R}^E : \norm{z-y^*} \leq \delta \}$.

When the chain is restarted at a fixed time $T$, we write
\[
x_N^{(T)}(u):=x_N(T+u),\qquad
z_N^{(T)}(u):=\phi_u(x_N(T)).
\]
Conditionally on $x_N(T)=x$, this fluid trajectory is $\phi_u(x)$.

The goal of this section is to show tightness of $\sqrt{N}(x_N(T_N/N) - y^*)$, where $T_N := \frac{N}{\lambda_{\rm eq}} \log N$. 

First, $x_N(u)$ is well approximated by the fluid trajectory $z_N(u)$ uniformly over all initial states.

\begin{lemma}\label{lem:fluidapprox}
For every fixed $u_0<\infty$, there is $C(u_0)<\infty$ such that, uniformly over all initial states,
\begin{align}
 \mathbb{E}\left[\sup_{0\le u\le u_0}
 || x_N(u)-z_N(u)||_2^2\right]
 \le \frac{C(u_0)}{N}.
\label{eq:unif_fluid_approx_fixed_intervals}
\end{align}
\end{lemma}
\begin{proof}
Let 
\[
M_N(u) := x_N(u) -  x_N(0)
 -\int_0^u b( x_N(v))\,dv.
\]

The first step is to bound $\mathbb E\left[
\sup_{0\le u\le u_0}\|M_N(u)\|_2^2
\right].$
Dynkin's formula shows that $M_N$ is a vector valued-martingale.

Denote by $M_{N,a}(u)$ the $a$-th coordinate of $M_N(u)$.

For \(s\in\mathcal S_+\), $\|\xi_s\|_2^2 = \sum_{a\in E}(\xi_s)_a^2 = 4.$

If the current state is \(x\), then the accelerated process $x_N$ jumps from \(x\) to $x+\frac{\xi_s}{N}$ at rate $\lambda_s^+(x):=2N x_ex_f$, and from \(x\) to $x-\frac{\xi_s}{N}$ at rate $\lambda_s^-(x):=2N x_{e'}x_{f'}$.

Since the compensator
\[
u\longmapsto
\int_0^u b\bigl( x_N(v)\bigr)\,dv
\]
is continuous, the jumps of \(M_N\) are precisely the jumps of
$x_N$. Thus, at a jump of type \(+\xi_s\), $\Delta M_{N,a} = \frac{(\xi_s)_a}{N}$, whereas, at a jump of type \(-\xi_s\), $\Delta M_{N,a} = -\frac{(\xi_s)_a}{N}.$

The jump sizes and jump rates are bounded on every finite time interval $[0,T]$, respectively by $C$ and $\Lambda$, thus $\langle M_{N,a} \rangle_T \leq C^2 \Lambda T < + \infty$. Therefore \(M_{N,a}\) is square-integrable, and $M_{N,a}(u)^2-\left\langle M_{N,a}\right\rangle_u$ is a martingale. Since \(M_{N,a}(0)=0\), taking expectations yields
\begin{align}
\mathbb E\left[M_{N,a}(u)^2\right]
=
\mathbb E\left[
\left\langle M_{N,a}\right\rangle_u
\right].
\label{eq:expectancy_crochet}
\end{align}

The quadratic variation of the coordinate
martingale \(M_{N,a}\) is

\begin{equation}
\begin{aligned}
\left\langle M_{N,a}\right\rangle_u
={}&
\int_0^u
\sum_{s\in\mathcal S_+}
2N x_{N,e}(v) x_{N,f}(v)
\left(\frac{(\xi_s)_a}{N}\right)^2\,dv
\\
&+
\int_0^u
\sum_{s\in\mathcal S_+}
2N x_{N,e'}(v) x_{N,f'}(v)
\left(\frac{(\xi_s)_a}{N}\right)^2\,dv
\\
={}&
\int_0^u
\sum_{s\in\mathcal S_+}
\frac{2}{N}
\left[
 x_{N,e}(v) x_{N,f}(v)
+
 x_{N,e'}(v) x_{N,f'}(v)
\right]
(\xi_s)_a^2\,dv.
\end{aligned}
\label{eq:quadr_variation}
\end{equation}

The sum of \eqref{eq:quadr_variation} over \(a\in E\) yields 
\[
\begin{aligned}
\sum_{a\in E}
\left\langle M_{N,a}\right\rangle_u
={}&
\int_0^u
\sum_{s\in\mathcal S_+}
\frac{2}{N}
\left[
 x_{N,e}(v) x_{N,f}(v)
+
 x_{N,e'}(v) x_{N,f'}(v)
\right]
\sum_{a\in E}(\xi_s)_a^2\,dv
\\
={}&
\int_0^u
\sum_{s\in\mathcal S_+}
\frac{8}{N}
\left[
 x_{N,e}(v) x_{N,f}(v)
+
 x_{N,e'}(v) x_{N,f'}(v)
\right]\,dv.
\label{eq:sum_crochet}
\end{aligned}
\]

Every coordinate of \( x_N(v)\) belongs to \([0,1]\). Hence $x_{N,e}(v) x_{N,f}(v)\le 1, x_{N,e'}(v) x_{N,f'}(v)\le 1.$

It follows that
\begin{align}
\sum_{a\in E}
\left\langle M_{N,a}\right\rangle_u
\le
\frac{16|\mathcal S_+|u}{N}.
\label{eq:bound_crochet_M}
\end{align}

Then, using \eqref{eq:expectancy_crochet},

\begin{align}
\mathbb E\left[\|M_N(u_0)\|_2^2\right]
= \sum_{a\in E} \mathbb E\left[M_{N,a}(u_0)^2\right]
= \sum_{a\in E} \mathbb E\left[ \left\langle M_{N,a}\right\rangle_{u_0} \right]
\le \frac{16|\mathcal S_+|u_0}{N}.
\label{eq:M_N_u_0}
\end{align}

It remains to pass from the value of the martingale at time \(u_0\) to
its supremum on \([0,u_0]\). 
\[
\begin{aligned}
\sup_{0\le u\le u_0}\|M_N(u)\|_2^2
=
\sup_{0\le u\le u_0}
\sum_{a\in E}|M_{N,a}(u)|^2
\le
\sum_{a\in E}
\sup_{0\le u\le u_0}|M_{N,a}(u)|^2.
\label{eq:sup_M_N}
\end{aligned}
\]

For each \(a\in E\), Doob's \(L^2\) maximal inequality gives
\begin{align}
\mathbb E\left[
\sup_{0\le u\le u_0}|M_{N,a}(u)|^2
\right]
\le
4\mathbb E\left[|M_{N,a}(u_0)|^2\right].
\label{eq:Doob_L2}
\end{align}
Using \eqref{eq:Doob_L2}, \eqref{eq:M_N_u_0},

\begin{align}
\mathbb E\left[
\sup_{0\le u\le u_0}\|M_N(u)\|_2^2
\right]
&\le
\sum_{a\in E}
\mathbb E\left[
\sup_{0\le u\le u_0}|M_{N,a}(u)|^2
\right]
\\
&\le
4\sum_{a\in E}
\mathbb E\left[|M_{N,a}(u_0)|^2\right]
\\
&=
4\mathbb E\left[\|M_N(u_0)\|_2^2\right] \\
&\leq \frac{64|\mathcal S_+|u_0}{N}.
\label{eq:control_L2_norm}
\end{align}

Since $b$ is polynomial on $\mathcal{Y}$ which is convex and compact, it is Lipschitz, there exists $L < \infty $, 
\[
||b(x) - b(y)||_2 \leq L ||x-y||_2, \quad x,y \in \mathcal{Y}.
\]

Let 
\[
\Delta_N(u) :=  x_N(u) - z_N(u), \quad 
D_N(t) := \sup_{0 \leq u \leq t} ||\Delta_N(u)||_2, \quad M_N^*(t) := \sup_{0 \leq u \leq t} ||M_N(u)||_2.
\]

Consequently,
\[
||\Delta_N(u)||_2 \leq ||M_N(u)||_2 + L \int_0^u ||\Delta_N(v)||_2 dv.
\]

Taking the supremum yields,
\[
D_N(t) \leq M_N^*(t) + L \int_0^t D_N(v) dv.
\]

Applying Gronwall's inequality and using the fact that $M^*_N(t)$ is non decreasing gives,
\[
D_N(t) \leq \exp(Lt) M^*_N(t).
\]

Finally,
\[
\sup_{0\le u\le u_0}
 || x_N(u)-z_N(u)||_2^2 \leq e^{2Lu_0} \sup_{0\le u\le u_0} ||M_N(u)||_2^2.
\]

Taking expectation and using \eqref{eq:control_L2_norm} yields the result.

\end{proof}

The following corollary provides a time $u_0$ at which the chain enters the neighbourhood of $y^*$ where all local estimates will hold.

\begin{corollary}\label{cor:smallball}
For every $\delta>0$, there exists a deterministic $u_0<\infty$ such that
\begin{align}
 \sup_{X(0)\in\mathcal{X}^N}
 \mathbb{P}\left(\norm{x_N(u_0)-y^*}>\delta\right)
 =O(N^{-1}).
\label{eq:entrance_small_fixed_neighbourhood}
\end{align}
\end{corollary}
\begin{proof}

For every $x\in\mathcal{Y}$, the $1$-strong convexity of $u\mapsto u\log u$ on $[0,1]$ and the first-order condition at $y^*$ give
\[
 H(x)-H(y^*)\ge\frac12||x-y^*||_2^2.
\]
Consequently denoting $y_{\min} = \min_{e \in E} y^*_e$,
\begin{equation}
    \norm{x-y^*}^2
 \le \frac{2}{y_{\min}}\bigl(H(x)-H(y^*)\bigr).
\label{eq:link_x_H_x}
\end{equation}

Since $\mathcal{Y}$ is compact, $H-H(y^*)$ is bounded above by a finite constant $H_{\max}$. Moreover, by \cref{prop:fluid},
\[
H(\phi_u(w))-H(y^*)
\le e^{-\lambda_{\rm dissip}u}\bigl(H(w)-H(y^*)\bigr),
\qquad \forall w\in\Y,\quad \forall u\ge0.
\]

Choose $u_0$ so that
\[
 \frac{2H_{\max}e^{-\lambda_{\rm dissip} u_0}}{y_{\min}}
 \le \frac{\delta^2}{4}.
\]

Then 
\[
\sup_{w \in \mathcal{Y}} \norm{\phi_{u_0}(w) - y^*}^2 \leq \frac{2}{y_{\min}} \sup_{w \in \mathcal{Y}} [H(\phi_u(w))-H(y^*)] \leq \frac{2 H_{\max}}{y_{\min}} e^{-\lambda_{\rm dissip} u_0} \leq \frac{\delta^2}{4},
\]
where \eqref{eq:link_x_H_x} is used evaluated in $u_0$.

In particular, $\norm{z_N(u_0) - y^*} \leq \delta/2$ uniformly in the initial sate. For every initial $X(0)$, applying Markov's inequality, using $\norm{h}^2 \leq y_{\min}^{-1} ||h||_2^2$ yields 
\begin{align*}
\mathbb{P}_{X(0)}(\norm{x_N(u_0) - y^*} > \delta) &\leq \mathbb{P}_{X(0)}(\norm{x_N(u_0) - z_N(u_0)} > \delta/2) \\
&\leq \frac{4}{\delta^2 y_{\min}} \mathbb{E}_{X(0)}[\sup_{0 \leq u \leq u_0} ||x_N(u) - z_N(u)||_2^2] \\
&\leq \frac{4 C(u_0)}{\delta^2 y_{\min} N},
\end{align*}
where the last inequality is \cref{lem:fluidapprox}. Taking the supremum over $X(0) \in \mathcal{X}^N$ proves \cref{eq:entrance_small_fixed_neighbourhood}.
\end{proof}

The following lemma guarantees that once the chain enters the neighbourhood where local estimates apply, it remains in the region where contraction holds.

\begin{lemma}\label{lem:stay} Fix $0<\delta<\rho$, with $\rho$ no larger than the radius in \cref{lemma:uniform_local_one_sided_contraction}.
Suppose $\norm{X(0)/N-y^*} \le\delta$, and recall
\[
 \sigma_X=\inf\{t\ge0:\norm{X(t)/N-y^*} \ge\rho\}.
\]
For every fixed $C_M<\infty$,
\begin{equation}
 \mathbb{P}(\sigma_X\le C_MN\log N)=O\!\left(\frac{\log N}{N}\right).
 \label{eq:exit}
\end{equation}
The estimate is uniform over initial states $X(0)$ in the $\delta$-ball.
\end{lemma}
\begin{proof}

For $X\in\mathcal{X}^N$, define
\[
 W(X):=\norm{X-Ny^*}^2.
\]

A jump $X\mapsto X+\xi$ changes $W$ by
\[
 W(X+\xi)-W(X)
 =2\ip{X-Ny^*}{\xi}+\norm{\xi}^2.
\]
Consequently, with $x=X/N$, the generator applied to $W$ reads, 
\[
 \mathcal L_NW(X)
 =2N\ip{x-y^*}{b(x)}+J(x),
\]
where
 $0\le J(x) = 2\sum_{s\in\mathcal{S}_+} (x_e x_f \norm{\xi_s}^2
 + x_{e'}x_{f'} \norm{-\xi_s}^2) \le J_0:=2\sum_{s\in\mathcal{S}_+}
 \bigl(\norm{\xi_s}^2+\norm{-\xi_s}^2\bigr)<\infty.$

Using \cref{lemma:uniform_local_one_sided_contraction} with $y=y^*$, for $\norm{x-y^*}\le\rho$,
\begin{align}
 \mathcal L_NW(X)
 \le-\frac{2\gamma}{N}W(X)+J_0.
\label{eq:gen_L_NW}
\end{align}

Set $V_N=W/N^2$. Stopped at $\sigma_X$,
\begin{align}
 M(t)=V_N(X(t\wedge\sigma_X))-V_N(X(0))
 -\int_0^{t\wedge\sigma_X}\mathcal L_NV_N(X(s))\,ds
 \label{eq:Mt_Dynkin}
\end{align}
is a martingale. By \eqref{eq:gen_L_NW}, $\mathcal L_NV_N\le J_0/N^2$ before $\sigma_X$.

Before the stopping time, 
\begin{align*}
|V_N(X+\xi) - V_N(X)| &= |\norm{x-y^* + \frac{\xi}{N}}^2 - \norm{x-y^*}^2| \\
&= |\frac{2}{N} \langle x-y^*, \xi \rangle_* + \frac{\norm{\xi}^2}{N^2}| \\
&\leq \frac{2 \rho \norm{\xi}}{N} + \frac{\norm{\xi}^2}{N^2} \\
&\leq \frac{J}{N}.
\end{align*}

Thus, a jump of $V_N$ has absolute size at most $J/N$, where $J$ depends only on $\rho,y^*$ and the finite switch set. The total jump rate is bounded by $1$, so $\langle M \rangle_T \leq (J/N)^2 (T \wedge \sigma_X) \leq (J/N)^2 T$ for every deterministic $T \geq 0$, since $M$ is stopped at $\sigma_X$. Thus, $M$ is square-integrable and $M(t)^2 - \langle M \rangle_t$ is a martingale. Then by Doob's inequality applied to $M(t)^2$,

$$
\mathbb{P}(\sup_{t \leq T} |M(t)| \geq a) \leq \frac{\mathbb{E}[M(T)^2]}{a^2} = \frac{\mathbb{E}[\langle M \rangle_T]}{a^2}.
$$

If $T=C_MN\log N$ with $C_M>0$, and $\sigma_X\le T$, then using the decomposition \eqref{eq:Mt_Dynkin} at $T$, for all large enough $N$,
\[
\sup_{0 \le t\le T}|M(t)| \ge
 \sup_{0 \le t\le T}M(t)
 \ge \rho^2-\delta^2-\frac{J_0T}{N^2}
 \ge \frac{\rho^2-\delta^2}{2}.
\]

Moreover
$$
\{ \sigma_X \leq T \} \subset \{ \sup_{0 \leq t \leq T} |M(t)| \geq \frac{\rho^2 - \delta^2}{2} \}.
$$

Choosing $a = (\rho^2 - \delta^2)/2$ and applying Markov's inequality yields 
\[
 \mathbb{P}(\sigma_X\le T)
 \le \frac{4\mathbb{E}\langle M \rangle_T}{(\rho^2-\delta^2)^2}
 =O\!\left(\frac{\log N}{N}\right).
\]
\end{proof}

The following lemma gives a bound on how accurately the chain $x_N(u)$ follows the fluid trajectory $z_N(u)$ while the chain remains in the neighborhood of $y^*$.

\begin{lemma}\label{lem:fluct} 
Fix $\delta > 0$ as in \cref{prop:sharp_decay}. Recall $$\sigma=\inf\{u\ge0:\norm{x_N(u)-y^*}\ge\rho \}.$$
There exists $C_F > 0$ such that for every initial state in the $\delta$-ball and every $u\ge0$,
\begin{equation}\label{eq:killed-error}
 \E\!\left[\norm{x_N(u)-z_N(u)}^2\1_{\{u<\sigma\}}\right]
 \le \frac{C_F}{N}(1-e^{-2\gamma u})\le\frac{C_F}{N}.
\end{equation}

Consequently, for every fixed $C_M < 0$, for $0\le u\le C_M\log N$ and $r>0$,
\begin{equation}\label{eq:fluct-tail}
 \mathbb{P}\!\left(\norm{x_N(u)-z_N(u)} \geq r/\sqrt N\right)
 \le C_F/r^2+O(\log N/N).
\end{equation}
\end{lemma}
\begin{proof}

The generator of the accelerated density process $x_N$ is
\[
 \mathcal G_N f(x)=N\sum_{s\in S}r_s(x)
       \{f(x+\xi_s/N)-f(x)\}.
\]
Set
\begin{equation}\label{eq:Q0}
 Q_0=\sup_{x\in\Y}\sum_{s\in S}r_s(x)\norm{\xi_s}^2<\infty,
 \qquad C_F=Q_0/(2\gamma).
\end{equation}
Finiteness of $Q_0$ follows from compactness of $\mathcal{Y}$ and of the finite jump set.

Let $V(u,x) = \norm{x-z_N(u)}^2$.
Let
$$
f(u) := \mathbb{E}[V(u,x_N(u)) 1_{u < \sigma}].
$$

To bound $f$, first compute $(\partial_u + \mathcal{G}_N)V(u,x)$ before the exist time. The presence of $1_{u<\sigma}$ does not allow to differentiate it directly. 

Compute both derivatives separately
$$
V(u,x+ \frac{\xi_s}{N}) - V(u,x) = \frac{2}{N} \langle x-z_N(u), \xi_s \rangle_* + \frac{1}{N^2} \norm{\xi_s}^2.
$$
Then
\begin{align*}
    \partial_u V(u,x) = - 2 \langle x - z_N(u), b(z_N(u)) \rangle_*.
\end{align*}
Similarly
\begin{align*}
\mathcal{G}_N V(u,x) &= 2 \langle x - z_N(u) , \sum_{s \in \mathcal{S}} r_s(x) \xi_s \rangle_* + \frac{1}{N} \sum_{s \in \mathcal{S}} r_s(x) \norm{\xi_s}^2 \\
&= 2 \langle x - z_N(u), b(x) \rangle_* + \frac{1}{N} \sum_{s \in \mathcal{S}} r_s(x) \norm{\xi_s}^2.
\end{align*}
Thus for $\norm{x-y^*} < \rho$, as $z_N(u)$ remains in the $\delta$-ball according to \cref{prop:sharp_decay}, applying \cref{lemma:uniform_local_one_sided_contraction} yields
\begin{align*}
 (\partial_u + \mathcal{G}_N) V(u,x)
 &= 2\ip{x-z_N(u)}{b(x)-b(z_N(u))}
   +\frac1N\sum_{s \in \mathcal{S}} r_s(x)\norm{\xi_s}^2\\
 &\le-2\gamma V(u,x)+Q_0/N.
\end{align*}

This bound holds only inside the $\rho$-ball. We therefore apply it to the process killed at $\sigma$.

To transfer this inequality to $f$, let
\[
I_N := \{ x \in N^{-1}\mathcal{X}^N : \norm{x-y^*} < \rho \}, \quad \hat{I}_N := I_N \cup \{ \dagger \},
\]
$\dagger$ being a cemetery state.

Define the killed process by
\[
\widehat{x}_N(u):=
\begin{cases}
x_N(u),&u<\sigma,\\
\dagger,&u\ge\sigma,
\end{cases}
\qquad
\hat{V}(u,c):=
\begin{cases}
V(u,c),&c\in I_N,\\
0,&c=\dagger.
\end{cases}
\]
The cemetery state $\dagger$ is absorbing, even if the original process
subsequently returns to $I_N$. In particular,
\[
f(u)=\E[\hat{V}(u,\widehat{x}_N(u))]
=\E[V(u,x_N(u))\mathbf{1}_{\{u<\sigma\}}].
\]

For $x\in I_N$, put $x_s=x+\xi_s/N$. The generator of the killed process satisfies
\begin{align*}
\widehat{\mathcal{G}}_N\widehat{V}(u,x)
&=N\sum_{\substack{s\in\mathcal{S}\\x_s\in I_N}}
r_s(x)[V(u,x_s)-V(u,x)]\\
&\quad+N\sum_{\substack{s\in\mathcal{S}\\x_s\notin I_N}}
r_s(x)[0-V(u,x)]\\
&=\mathcal{G}_N V(u,x)
-N\sum_{\substack{s\in\mathcal{S}\\x_s\notin I_N}}r_s(x)V(u,x_s)\\
&\le\mathcal{G}_N V(u,x),
\end{align*}
because $V\ge0$. Moreover,
$\partial_u\hat{V}(u,\dagger)=\widehat{\mathcal{G}}_N\hat{V}(u,\dagger)=0$.
Consequently, for every $c\in\widehat I_N$,
\[
(\partial_u+\widehat{\mathcal{G}}_N)\hat{V}(u,c)
\le-2\gamma\hat{V}(u,c)+\frac{Q_0}{N}\mathbf{1}_{\{c\in I_N\}}.
\]

It remains to show that $f'(u) = \E\bigl[(\partial_u+\widehat{\mathcal{G}}_N)\hat{V}(u,\widehat{x}_N(u))\bigr]$.

Let $p_u(c):=\mathbb{P}(\widehat{x}_N(u)=c)$, and let
$\widehat q(a,c)$ be the generator matrix of $\widehat{x}_N$ on the finite
state space $\widehat I_N$. The Kolmogorov forward equations give
\[
p'_u(c)=\sum_{a\in\widehat I_N}p_u(a)\widehat q(a,c).
\]
Since $\widehat I_N$ is finite and $\hat{V}$ is continuously differentiable in
its time variable, differentiating the finite sum for $f$ yields
\begin{align*}
f'(u)
&=\sum_{c\in\widehat I_N}p'_u(c)\hat{V}(u,c)
+\sum_{c\in\widehat I_N}p_u(c)\partial_u\hat{V}(u,c)\\
&=\sum_{a\in\widehat I_N}p_u(a)
\sum_{c\in\widehat I_N}\widehat q(a,c)\hat{V}(u,c)
+\sum_{c\in\widehat I_N}p_u(c)\partial_u\hat{V}(u,c)\\
&=\E\bigl[(\partial_u+\widehat{\mathcal{G}}_N)\hat{V}(u,\widehat{x}_N(u))\bigr].
\end{align*}

Finally,
\begin{align*}
f'(u)
&\le-2\gamma f(u)+\frac{Q_0}{N}\mathbb{P}(u<\sigma_X)\\
&\le-2\gamma f(u)+\frac{Q_0}{N}.
\end{align*}
Because $x_N(0)=z_N(0)$ and $x_N(0)\in I_N$, we have $f(0)=0$.
Multiplying by $e^{2\gamma u}$ and integrating gives
\[
f(u)\le\frac{Q_0}{N}\int_0^u e^{-2\gamma(u-v)}\,dv
=\frac{C_F}{N}(1-e^{-2\gamma u})\le\frac{C_F}{N},
\]
where $C_F$ is constant, which could be taken as $Q_0/(2\gamma)$, which proves \eqref{eq:killed-error}.

Finally,
\begin{align*}
\mathbb{P}\!\left(\|x_N(u)-z_N(u)\|_*\geq\frac r{\sqrt N}\right)
&\le\mathbb{P}\!\left( \{ \|x_N(u)-z_N(u)\|_*\geq\frac r{\sqrt N} \} \cap \{ u<\sigma \} \right)
+\mathbb{P}(\sigma\le u)\\
&\le\frac N{r^2}\E\left[\|x_N(u)-z_N(u)\|_*^2\mathbf{1}_{\{u<\sigma\}}\right]
+\mathbb{P}(\sigma\le u)\\
&\le\frac{C_F}{r^2}+O(\log N/N).
\end{align*}
Here Markov's inequality is applied with the survival indicator inside the expectation, and the last line uses \eqref{eq:killed-error} and \eqref{eq:exit} for $0\le u\le C_M\log N$, since $\mathbb{P}(\sigma \leq u) = \mathbb{P}(\sigma_X \leq Nu)$.
This proves \eqref{eq:fluct-tail}.

\end{proof}

Finally, the following proposition combines previous estimates to show tightness of the distance of $(X(T_N)-Ny^*)/\sqrt{N}$.

\begin{proposition}\label{prop:tight}
Recall $T_N = N \log N / \lambda_{\rm eq}$. There exist constants $R_0,C_0,C_1<\infty$ such that for all sufficiently large admissible $N$ and all $R\ge R_0$, 
\begin{align}
 \sup_{X(0)\in\XN}
 \mathbb{P}_{X(0)}\bigl(\norm{X(T_N) - Ny^*} > R \sqrt{N} \bigr)
 &\le C_0/R^2+\eta_N,\label{eq:tight-chain}\\
 \pi_N\{Y:\norm{Y-Ny^*}>R\sqrt N\}
 &\le C_0/R^2+\eta_N,\label{eq:tight-stat}
\end{align}

where $\eta_N=C_1(1+\log N)/N\to0$.
\end{proposition}
\begin{proof}
Define 

$$
a_N := \frac{T_N}{N}, \quad A_{N,R}:=\left\{\|x_N(a_N)-y^*\|_*>\frac R{\sqrt N}\right\} = \left\{\|X(T_N)-Ny^*\|_*>R\sqrt N\right\}.
$$

The goal is to prove that 
$$
\mathbb{P}_{X(0)}(A_{N,R}) \leq C_0/R^2 + \eta_N,
$$
where $C_0$ and $\eta_N$ are independent of $X(0)$.

Fix $\delta>0$ from \cref{prop:sharp_decay}. By \cref{cor:smallball}, choose a deterministic $T<\infty$ such that
\begin{equation}\label{sec8:eq26}
\sup_{X(0)\in\mathcal{X}^N}\mathbb{P}_{X(0)}\{\|x_N(T)-y^*\|_*>\delta\}
\le C_{\mathrm{init}}/N,
\end{equation}
for all sufficiently large $N$. 

For large $N$, the remaining time $u_N:=a_N-T$ is positive.
Recall that $x_N^{(T)}(u)=x_N(T+u)$ and $z_N^{(T)}(u)=\phi_u(x_N(T))$. In particular,
\begin{align}
\|x_N(a_N)-y^*\|_*
\le\|x_N^{(T)}(u_N)-z_N^{(T)}(u_N)\|_*
+\|z_N^{(T)}(u_N)-y^*\|_*.
\label{eq:dec_A_B}
\end{align}

Both terms are bounded separately.

Fix an initial state $X(0) \in\mathcal{X}^N$, and set
\[
G_N:=\{\|x_N(T)-y^*\|_*\le\delta\}.
\]

On $G_N$, $x_N(T)$ belongs to the $\delta$-ball.
\Cref{prop:sharp_decay} therefore gives, on this event,
\[
\begin{aligned}
\|z_N^{(T)}(u_N)-y^*\|_*
&\le2\|x_N(T)-y^*\|_*e^{-\kappa_*u_N}\\
&\le2\delta e^{-\kappa_*(a_N-T)}=\frac{C_D}{\sqrt N},
\qquad C_D:=2\delta e^{\kappa_*T}.
\end{aligned}
\]
Let $R_0:=\max\{1,2C_D\}$ and fix $R\ge R_0$. Define
\[
\begin{aligned}
B&:=\left\{\|x_N^{(T)}(u_N)-z_N^{(T)}(u_N)\|_*>\frac R{2\sqrt N}\right\}.
\end{aligned}
\]
The preceding decomposition \eqref{eq:dec_A_B} and $R-C_D\ge R/2$ imply
\[
A_{N,R}\cap G_N\subset B\cap G_N.
\]

Conditionally on $\mathcal F_T = \sigma\bigl(x_N(v):0\le v\le T\bigr)$, the Markov property identifies the restarted process with the chain started from $x_N(T)$. On $G_N$, \cref{lem:fluct} applies to the new initial state $x_N(T)$. Since $0<u_N\le a_N=(2\kappa_*)^{-1}\log N$, its estimate \eqref{eq:fluct-tail}, with $r=R/2$, yields
\[
\mathbb{P}_{X(0)}(B\mid\mathcal F_T)
\le\frac{4C_F}{R^2}+C_{\mathrm{exit}}\frac{\log N}{N}
\qquad\text{almost surely on }G_N.
\]
The constant $C_{\mathrm{exit}}$ is independent of the initial state, $R$, and $N$ (for all sufficiently large $N$). Because $G_N$ is $\mathcal F_T$-measurable, we obtain
\begin{align*}
\mathbb{P}_{X(0)}(A_{N,R})
&\le\mathbb{P}_{X(0)}(B\cap G_N)+\mathbb{P}_{X(0)}(G_N^c)\\
&=\mathbb{E}_{X(0)}\!\left[\mathbf{1}_{G_N}\mathbb{P}_{X(0)}(B\mid\mathcal F_T)\right]
+\mathbb{P}_{X(0)}(G_N^c)\\
&\le\frac{4C_F}{R^2}
+C_{\mathrm{exit}}\frac{\log N}{N}+\frac{C_{\mathrm{init}}}{N},
\end{align*}
where the last term is bounded using \eqref{sec8:eq26}. Taking the supremum over initial conditions $X(0) \in\mathcal{X}^N$ proves \eqref{eq:tight-chain}, for example
with $C_0=4C_F$ and $C_1=C_{\mathrm{exit}}+C_{\mathrm{init}}$.

The stationary law was already derived in \cref{eq:stat_law} in \cref{sec:macro_chain_fluid_drift}.
Average \eqref{eq:tight-chain} over $X(0) \sim\pi_N$ and use
$\pi_NP_{T_N}^N=\pi_N$ to obtain \eqref{eq:tight-stat}.

\end{proof}

\section{Contraction of the macroscopic chain after time \texorpdfstring{$T_N$}{TN}}
\label{sec:bbl}

This section provides the contraction argument for the macroscopic chain starting at time \(T_N\). The proof relies on Proposition 3.10 of \cite{barbour2026convergence} which we restate in its $\mathbb{Z}^d$ setting as follows :

\begin{proposition}[{\cite[Proposition~3.10]{barbour2026convergence}}]
\label{prop:BBL}
Let $\Tilde{\mathcal{Y}}\subset\mathbb{R}^d$ be a closed set, and let
$\widetilde P_u^n$ be the transition semigroup of a continuous-time
Markov chain $K^n(u)$ on the state space $\mathbb{Z}^d\cap n\Tilde{\mathcal{Y}}$.
Assume the following three conditions.

\textbf{Assumption 1:}
The transitions of $K^n(u)$ are
\[
    k\longrightarrow k+J_s
    \quad\text{at rate }n\widetilde r_s(k/n),\qquad s\in  \mathcal{S},
\]
where $ \mathcal{S}$ is fixed and finite, $J_s\in\mathbb{Z}^d$, and
$\widetilde r_s:\Tilde{\mathcal{Y}}\to[0,\infty)$ are continuously
differentiable and independent of $n$.

\textbf{Assumption 2:}
Every vector in $\mathbb{Z}^d$ is a finite sum of allowed jumps:
\[
    \mathbb{Z}^d
    =
    \left\{
        \sum_{\ell=1}^{m}J_{s_\ell}:
        m\ge0,\ s_\ell\in  \mathcal{S}
    \right\}.
\]

\textbf{Assumption 3:}
The drift
\[
    \widetilde b(v):=\sum_{s\in S}\widetilde r_s(v)J_s
\]
satisfies $\widetilde b(c)=0$, with
$c$ an interior point of $\Tilde{\mathcal{Y}}$ and
$\widetilde r_s(c)>0$ for every $s\in \mathcal{S}$.
Moreover, for some $\kappa>0$,
\[
    \operatorname{Re}\lambda<-\kappa
    \qquad
    \text{for every }
    \lambda\in\operatorname{Spec}\bigl(D\widetilde b(c)\bigr).
\]

Then there exist a symmetric positive-definite matrix $M_B$,
constants $\delta_1,k_B,u_B>0$ and $n_B<\infty$,
independent of $n$, such that, for every $n\ge n_B$ and all
$k,\ell\in\mathbb{Z}^d\cap n\Tilde{\mathcal{Y}}$ satisfying
\[
    \|k-nc\|_{M_B},\ \|\ell-nc\|_{M_B}
    \le n\delta_1/2,
\]
we have
\[
    \dtv{\widetilde P_{u_B}^n(k,\cdot)}
         {\widetilde P_{u_B}^n(\ell,\cdot)}
    \le \frac{k_B}{\sqrt n}\|k-\ell\|_{M_B},
\]
where $\|v\|_{M_B}:=(v^{\mathsf T}M_Bv)^{1/2}$.
\end{proposition}

To construct integer coordinates for the chain, we need the following rounding lemma.

\begin{lemma}\label{lem:round}
For every admissible $N$ and every $z\in\Y$, there is $X\in\XN$ with
$|X_e-Nz_e|<1$ for every $e \in E$. Moreover

\end{lemma}
\begin{proof}
Let $N$ admissible and $z \in \Y$. Consider the real-valued table $Nz$, whose margins are integers. We first define a rounding procedure leading to $X\in\XN$ such that $|X_e-Nz_e|<1$ for every $e \in E$.

If every entry of $Nz$ is an integer, choose $X = Nz$. 

Otherwise, consider the set of edges entries $Nz_e$ for $e \in E$ such that $Nz_e \notin \mathbb{Z}$. Consider the graph of all such, non integer valued, entries. 

First, in this graph, a vertex $i$ cannot have exactly one incident edge $(i,j)$: its corresponding margin $Np_i$, if $i \in V_{\ell}$, or $Nq_i$, if $i \in V_r$, is integral and subtracting the sum of the integral entries to it, would make the entry corresponding to the incident edge integral. Thus every nonisolated vertex of this graph has degree at least two. A finite graph with that property contains a cycle. Since the graph is bipartite, the cycle has even length.

Let $\alpha > 0$ to be chosen later. Consider such a simple cycle and add $\alpha$ and $-\alpha$ alternately around. Choose $\alpha>0$ to be the smallest distance to the next integer above on a $+\alpha$ edge or below on a $-\alpha$ edge. Denote by $\Tilde{X}$ the modified table. This construction preserves margins, no entry becomes negative, at least one entry becomes integral, and no integral entry is changed. Every modified entry
stays between the floor and ceiling of its original value so $|\Tilde{X}_e - Nz_e| < 1$ for every $e$. Furthermore the number of
nonintegral entries strictly decreases. So iterating yields the desired $X$ after at most
$|E|$ steps. 
\end{proof}

The following lemma allows us to consider the transitions of the chain $X$ as moves on $\mathbb{Z}^d$.

\begin{lemma}\label{lemma:B}
There exists a matrix $B$ whose columns form both an $\mathbb{R}$-basis
of $F$ and a $\mathbb{Z}$-basis of $F_{\mathbb{Z}}$. In particular, there exists $d \in \mathbb{N}$ such that: 
\[
B\mathbb{R}^d=F,
\qquad
B\mathbb{Z}^d=F_{\mathbb{Z}}.
\]
\end{lemma}

\begin{proof}
    Recall 
    $$
 F=\left\{h=(h_{ij})_{(i,j)\in E}\in\mathbb{R}^E:
 \sum_{j\sim i}h_{ij}=0\ \text{for all } i\in V_\ell,
 \quad
 \sum_{i\sim j}h_{ij}=0\ \text{for all } j\in V_r
 \right\}.
    $$
    Consider G. Define an arbitrary order on its edges. Take a spanning tree in each connected component of $G$. Denote the forest by $\mathcal{F}$. Denote by $\{e\}_{e \notin \mathcal{F}}$ the set of nonforest edges and denote by $d$ its cardinal. Each nonforest edge $e$ creates a unique even cycle with a tree of the forest. For every $e$, attribute $+1,-1$ values to the edges alternating on the cycle, starting with $+1$ on $e$, and $0$ values to all the other edges. Define $b^{(e)}$ the vector of the edge values in order. 

    Consider $B$ to be the collection of the $b^{(e)}$ for $e \notin \mathcal{F}$. To prove that $\{b^{(e)}\}_{e \notin \mathcal{F}}$ is a linearly independent family, notice that 
    $$
    b^e_f = \begin{cases}
         1, & \text{ if } f=e \\
         0, & \text{ if } f\neq e
    \end{cases}
    \quad (e,f \notin \mathcal{F}).
    $$

    Now to prove that $\{b^{(e_i)}\}_{e_i \notin \mathcal{F}}$ is a spanning family, let $h \in F$. Let 
    $$h' := h - \sum_{e \notin \mathcal{F}} h_e b^e.$$
    $h'$ has zero margins and zero entries outside the forest. Consider a leaf of the forest ; it is incident to a single edge of the forest, denoted $l$. Thus, $h'_l = 0$ because $h'$ has zero margins and vanishes outside of the forest. Successively deleting leaves proves that $h'= 0$. 
    Finally, $h = \sum_{e \notin \mathcal{F}} h_e b^e.$

    Thus
\begin{equation}\label{eq:B}
 B:\R^d\longrightarrow F\ \text{is an isomorphism}, \quad B \R^d = F.
\end{equation}

Every $b^{(e)}$ is integral, so $B\mathbb{Z}^d \subset F_{\mathbb{Z}}$. Conversely, if $h \in F_{\mathbb{Z}}$, the coefficients $h_e$ in the preceding decomposition are integers. Thus $B\Z^d=F_{\Z}$.

\end{proof}

Let $D_0$ be the least common multiple of the reduced denominators of all margins $p_i,q_j$ for $i \in V_{\ell}, j \in V_r$. Admissible sizes are exactly $N=D_0n$, $n\in\N$.
By \cref{lem:round}, choose $X^{\rm ref}\in\mathcal X^{D_0}$ and put $z^{\rm ref}=X^{\rm ref}/D_0$. Then $Nz^{\rm ref}$ is integral for every admissible $N$. Using \cref{lemma:B}, $X \in \XN$ can be written as 
$$
X = N z^{ref} + Bk, \quad k \in \mathbb{Z}^d.
$$

Finally, we are now in a position to state and prove \cref{lem:smoothing} below, which provides a bound on the difference between distributions of two chains at time $O(N)$, that depends on the initial distance $\norm{.}$ between them.   

\begin{proposition}\label{lem:smoothing}
There exist $\rho_B,K_B,u_B>0$ and $N_B<\infty$, independent of $N$,
such that, for admissible $N\ge N_B$ and $X,Y\in\XN$ with
$\norm{X/N-y^*},\norm{Y/N-y^*}\le\rho_B$,
\begin{equation}\label{eq:smoothing}
 \dtv{P_{Nu_B}^N(X,\cdot)}{P_{Nu_B}^N(Y,\cdot)}
 \le \frac{K_B}{\sqrt N}\norm{X-Y}.
\end{equation}
\end{proposition}

\begin{proof}[Proof of \cref{lem:smoothing}]

First, we check that the assumptions from \cref{prop:BBL} stand to apply the corresponding result.

Reindex by $n=N/D_0$ and define the accelerated coordinate process
\[
 K^n(u)=B^{-1}\{X(Nu)-Nz^{\rm ref}\},\qquad
 \Tilde{\mathcal{Y}} =D_0B^{-1}(\Y-z^{\rm ref}).
\]
Its state space is exactly $\Z^d\cap n \Tilde{\mathcal{Y}}$. Indeed, for every $n \in \mathbb{N}$, $X(Nu)-Nz^{\rm ref} \in F_{\mathbb{Z}}.$ Thus, $ B^{-1}\{X(Nu)-Nz^{\rm ref}\} \in \mathbb{Z}^d$. Furthermore, $B^{-1}\{X(Nu)-Nz^{\rm ref}\} = n D_0 B^{-1} \{\frac{X(Nu)}{N} - z^{ref} \} \in n D_0 B^{-1} \{\mathcal{Y} - z^{ref}\} = n \Tilde{\mathcal{Y}}$. Conversely, for $k \in \mathbb{Z}^d \cap n \Tilde{\mathcal{Y}}$, set $X := N z^{\rm ref} + Bk$. Then $X$ is integral and $X/N \in \mathcal{Y}$, so $X \in \mathcal{X}^N$, and $B^{-1}(X-N z^{\rm ref}) = k$.

Let
\[
\begin{array}{l l}
  \phi : & \XN \longrightarrow \mathbb{Z}^d \cap n \Tilde{\mathcal{Y}} \\
      & X \longmapsto B^{-1} (X - N z^{ref}).
\end{array}
\]
$\phi$ is thus well-defined and is a bijection.

Construct the jumps $J_s := B^{-1} \xi_s$, which belong to $\mathbb{Z}^d$ by \cref{lemma:B}. Condition \eqref{irred:ass-lattice} and $B \mathbb{Z}^d = F_{\mathbb{Z}}$ give 
$$
\text{Span}_{\mathbb{Z}} \{ B^{-1} \xi_s, s \in \mathcal{S} \} = \text{Span}_{\mathbb{Z}} \{ J_s, s \in \mathcal{S} \} = \mathbb{Z}^d.
$$

Since $\mathcal{S}$ contains both orientations of each switch, negative integer coefficients can be replaced by reverse jumps. Every vector in $\mathbb{Z}^d$ is therefore a finite sum of allowed jumps, verifying Assumption 2 of \cref{prop:BBL}.

The set of $\{ \xi_s, s \in  \mathcal{S} \}$ is finite. Consider the corresponding inverse map  

\[
\begin{array}{l l}
  \psi : & \Tilde{\mathcal{Y}} \longrightarrow \mathcal{Y} \\
      & v \longmapsto z^{ref} + Bv/D_0.
\end{array}
\]

In particular, $\psi(K^n(u)/n) = X(Nu)/N$.

The jump $J_s$ then has rate
\begin{equation}\label{eq:coordinate-rates}
 n\widetilde r_s(K^n/n),\qquad
 \widetilde r_s(v)=D_0r_s(\psi(v)),\qquad r_s(x)=2x_ex_f.
\end{equation}
Here $e,f$ are two edges consumed by the oriented switch $s$. These are nonnegative polynomial functions on $\mathcal S$.
If a jump would leave the state space, an integer count it consumes is zero, so its rate is zero. This verifies Assumption 1 of \cref{prop:BBL}.

The set $\mathcal S$ is fixed (independent of $n$ and $N$), compact thus closed, and has nonempty interior in $\mathbb{R}^d$. 
Indeed, the equilibrium coordinate is $c=D_0B^{-1}(y^*-z^{\rm ref})$. Take a perturbation $w \in \mathbb{R}^d$.
$$
\psi(c+w) = y^* + \frac{Bw}{D_0}.
$$
Because $y_e^*>0$, for small enough $w$, $\psi(c+w)$ remain strictly positive, so $\psi(c+w) \in \mathcal{Y}$, so $c+w \in \Tilde{\mathcal{Y}}$. So $c$ is an interior point of $\Tilde{\mathcal{Y}}$.

For every $s \in \mathcal{S}$, $\widetilde r_s(c)>0$.
The coordinate drift is
\[
 \widetilde b(v)=D_0B^{-1}b(\psi(v)),\qquad
 D\widetilde b(c)=B^{-1}\bigl(Db(y^*)|_F\bigr)B.
\]

We have $\Tilde{b}(c) = D_0B^{-1}b(y^*) = 0$. By \cref{lem:spectral},$DB(y^*)|_F$ is self-adjoint and strictly negative definite, with largest eigenvalue $-\kappa_*$. Hence the real parts of the eigenvalues of $D\Tilde{b}(c)$ are strictly below $-\kappa_*/2$. This verifies Assumption 3 of \cref{prop:BBL}.

\Cref{prop:BBL} thus applies. For $n \geq n_B$, for $k,\ell$ in a fixed sufficiently small density neighbourhood of $c$, that is, $||k-nc||_{M_B}, ||\ell - nc||_{M_B} \leq n \delta_1 / 2$, it gives
\begin{align}
    \dtv{\widetilde P_{u_B}^n(k,\cdot)}
         {\widetilde P_{u_B}^n(\ell,\cdot)}
    \le \frac{k_B}{\sqrt n}\|k-\ell\|_{M_B},
    \label{eq:BBL}
\end{align}
where $\|v\|_{M_B}:=(v^{\mathsf T}M_Bv)^{1/2}$. Here $\Tilde{P}^n$ is the transition semigroup of $K^n$. For the original state $X,Y \in \mathcal{X}^N$, set $k = \phi(X)$ and $\ell = \phi(Y)$.

Verify the starting neighbourhoods. The norm $\|\cdot\|_{M_B}$ is a fixed positive-definite norm.
Since $B^{-1}$ is a linear map on a finite-dimensional space, there exists $C_B$ such that
$$
\|B^{-1}h\|_{M_B}\le C_B\norm h, \quad \text{for } h\in F.
$$

Since $k-nc=B^{-1}(X-Ny^*)$, 
$$
||k - nc||_{M_B} \leq C_B N ||X/N - y^*||_*.
$$

Assume $||X/N - y^*||_* \leq \rho_B$. Then,

$$
||k - nc||_{M_B} \leq C_B D_0 n \rho_B \leq n \delta_1 / 2, \quad \text{for } \rho_B \leq \frac{\delta_1}{2 D_0 C_B}.
$$

The same argument establishes $||\ell-nc||_{M_B} \leq n \delta_1 / 2$.

Second,
$$
k - \ell = B^{-1}(X-Y), \quad ||k-\ell||_{M_B} \leq C_B ||X-Y||_*.
$$

Consequently, the coordinate map being bijective, it preserves total variation distance, \eqref{eq:BBL} becomes
\begin{align*}
d_{TV}(P^N_{N u_B}(X,\cdot), P^N_{N u_B}(Y, \cdot)) & \leq \frac{k_B C_B}{\sqrt{n}} ||X-Y||_* \\
& \leq \frac{k_B C_B \sqrt{D_0}}{\sqrt{N}} ||X-Y||_*.
\end{align*}

Setting $K_B = k_B C_B \sqrt{D_0}$, choosing $\rho_B = \delta_1/(2D_0C_B)$ and $N_B = D_0 n_B$, yields \eqref{eq:smoothing}

$$
d_{TV}(P^N_{N u_B}(X,\cdot), P^N_{N u_B}(Y, \cdot)) \leq \frac{K_B}{\sqrt{N}} ||X-Y||_*.
$$
\end{proof}

\section{Uniform coupling and upper bound}\label{sec:upper}

Define
\[
\bar d_N(t)
:=\max_{X_0,Y_0\in\mathcal{X}^N}
\dtv{P_t^N(X_0,\cdot)}{P_t^N(Y_0,\cdot)}.
\]
The standard inequality $d_N(t)\le\bar d_N(t)$ shows that it suffices to establish an upper bound on $\bar d_N(t)$ to obtain an upper bound on $d_N(t)$.

To this end, for each pair of initial states $X_0,Y_0\in\mathcal{X}^N$, consider a coupling $(X(t),Y(t))_{t\ge0}$: a joint construction of two processes whose marginal laws are those of the original chain started from $X$ and $Y$, respectively. Writing $\mathbb{P}_{X,Y}$ for the joint law of this coupling, the coupling inequality gives
\[
\dtv{P_t^N(X_0,\cdot)}{P_t^N(Y_0,\cdot)}
\le \mathbb{P}_{X,Y}\bigl(X(t)\neq Y(t)\bigr).
\]
Consequently,
\[
d_N(t)\le\bar d_N(t)
\le\max_{X,Y\in\mathcal{X}^N}
\mathbb{P}_{X,Y}\bigl(X(t)\neq Y(t)\bigr).
\]
Thus, it suffices to construct couplings for which the probability that the two chains differ at time $t$ can be bounded uniformly over their initial states.


We introduce a uniform coupling.  For each $s\in\mathcal{S}$, we associate a rate-one Poisson process that we associate to a clock ring.  At a ring time, with a common independent uniform random variable $U$ on $[0,1]$, the chain $X$ performs $s$ if
$$
U\le r_s(X/N),
$$
and $Y$ performs $s$ if
$$
U\le r_s(Y/N).
$$
Recall that $r_s(x):=2x_ex_f\le1/2$ thus these are valid acceptance probabilities, and the marginal chains have the required jump rates.

Set
$$
Z(X,Y):=\|X-Y\|_*^2.
$$
Let $\mathcal{L}^c$ denote the generator of the coupled pair.

\begin{lemma}
\label{lemma:exact_coupled_generator_identity}
For $x=X/N$ and $y=Y/N$,
$$
\begin{aligned}
\mathcal{L}^c Z(X,Y)
={}&2\left\langle D^{-1}(X-Y),b(x)-b(y)\right\rangle\\
&+\sum_{s\in\mathcal{S}}q_s\,|r_s(x)-r_s(y)|,
\end{aligned}
$$
where $
q_s:= \frac{1}{y_e^*} + \frac{1}{y_f^*} + \frac{1}{y_{e'}^*} + \frac{1}{y_{f'}^*}.
$

Consequently, as long as $x$ and $y$ belong to the $\rho$-ball around $y^*$,
there exists a constant $C_R<\infty$, independent of $N$, such that
$$
\mathcal{L}^c Z(X,Y)
\le -\frac{2\gamma}{N}Z(X,Y)
+\frac{C_c}{N}\sqrt{Z(X,Y)}.
$$
\end{lemma}

\begin{proof}
Fix $s\in\mathcal{S}$ and write
$$
d_s:=r_s(x)-r_s(y),
\qquad
g_s:=\langle D^{-1}(X-Y),\xi_s\rangle.
$$
If only $X$ jumps, then
$$
Z(X+\xi_s,Y)-Z(X,Y)=2g_s+q_s.
$$
If only $Y$ jumps, then
$$
Z(X,Y+\xi_s)-Z(X,Y)=-2g_s+q_s.
$$

Under the common-uniform coupling, the first event has rate $(d_s)_+$ and the second has rate $(-d_s)_+$. The rate of simultaneous $s$-jumps is $\min\{r_s(x),r_s(y)\}$. But their contribution to $\norm{X-Y}^2$ is zero. The contribution of switch $s$ to $\mathcal{L}^cZ$ is
therefore
$$
(d_s)_+(2g_s+q_s)+(-d_s)_+(-2g_s+q_s) = 2d_sg_s+q_s|d_s|.
$$
Using $(d_s)_+-(-d_s)_+=d_s, (d_s)_++(-d_s)_+=|d_s|$.

Summing over $s$ yields
$$
\sum_{s\in\mathcal{S}}2d_sg_s + q_s\,|r_s(x)-r_s(y)| 
=2\left\langle D^{-1}(X-Y),b(x)-b(y)\right\rangle + \sum_{s\in\mathcal{S}} q_s\,|r_s(x)-r_s(y)|,
$$
which proves the identity.

Now suppose that $x$ and $y$ lie in the $\rho$-ball around $y^*$.  Since $X-Y=N(x-y)$, \cref{lemma:uniform_local_one_sided_contraction} gives
$$
\begin{aligned}
2\left\langle D^{-1}(X-Y),b(x)-b(y)\right\rangle
&=2N\left\langle D^{-1}(x-y),b(x)-b(y)\right\rangle\\
&\le -2\gamma N\|x-y\|_*^2 \\
&=-\frac{2\gamma}{N}Z(X,Y).
\end{aligned}
$$
For the second term, 
$$
\begin{aligned}
|r_s(x)-r_s(y)|
&=2|x_ex_f-y_ey_f|\\
&\le2|x_e-y_e|\,|x_f|+2|y_e|\,|x_f-y_f|\\
&\le2|x_e-y_e|+2|x_f-y_f|\\
&\le4\|x-y\|_*.
\end{aligned}
$$
Hence, with
$
C_c:=4\sum_{s\in\mathcal{S}}q_s,
$
we have
$$
\sum_{s\in\mathcal{S}}q_s|r_s(x)-r_s(y)|
\le C_c\|x-y\|_*
=\frac{C_c}{N}\sqrt Z.
$$
Combining the two estimates proves the stated drift bound.
\end{proof}

\begin{lemma}\label{lem:localTV}
For every fixed $R<\infty$ and $s\ge0$,
\begin{equation}\label{eq:local-TV}
 \limsup_{N\to\infty}
 \sup_{\substack{X_0,Y_0\in\XN:\\
             \norm{X_0-Ny^*},\norm{Y_0-Ny^*}\le R\sqrt N}}
 \dtv{P_{N(s+u_B)}^N(X_0,\cdot)}{P_{N(s+u_B)}^N(Y_0,\cdot)}
 \le 2K_BR e^{-\gamma s/2}.
\end{equation}
\end{lemma}
\begin{proof}

Set $\rho_0 := \min(\rho,\rho_B) > 0$ and let

Let
$$
\tau = \inf\{ u \geq 0 : \norm{X(u)/N - y^*} \geq \rho_0
\text{ or } \norm{Y(u)/N - y^*} \geq \rho_0 \}.
$$

The goal is to control the distance between $X$ and $Y$ after time $Ns$ assuming $X/N$ and $Y/N$ are still in the $\rho_0$-ball, that is assuming $\tau > Ns$. To this end a bound on $\mathbb{E}[\norm{X(t) - Y(t)} 1_{t < \tau}]$ is sought. Let $g(t) =\mathbb{E}[Z(X(t),Y(t)) 1_{t < \tau}] $.
Use the common-uniform coupling defined above. \Cref{lemma:exact_coupled_generator_identity} gives :
$$
\mathcal{L}^c Z \leq \frac{-2\gamma}{N} Z
+ \frac{C_c}{N} \sqrt{Z}.
$$

Using and expanding
$\left(\sqrt{\gamma}\sqrt{Z}
-\frac{C_c}{2\sqrt{\gamma}}\right)^2 \geq 0$,

$$
\mathcal{L}^c Z
\leq -\frac{\gamma}{N} Z + \frac{C_c^2}{4 \gamma N}.
$$

The same reasoning with the cemetery state from the proof of
\cref{lem:fluct} stands and leads to

$$
g'(t) \leq -\frac{\gamma}{N} g(t)
+ \frac{C_c^2}{4 \gamma N}.
$$
This yields
\begin{align*}
g(t)
&\leq \left[g(0) + \frac{C_c^2}{4 \gamma^2}
(e^{\gamma t/N} - 1)\right]e^{-\gamma t/N} \\
&\leq 4R^2N e^{-\gamma t/N} + \frac{C_c^2}{4 \gamma^2}.
\end{align*}

By Cauchy-Schwarz inequality,
$$
\mathbb{E}[\norm{X(t) - Y(t)} 1_{t < \tau}]
\leq
\mathbb{E}[\norm{X(t) - Y(t)}^2 1_{t < \tau}]^{\frac{1}{2}}
= g(t)^{\frac{1}{2}}.
$$

Using $\sqrt{a+b} \leq \sqrt{a} + \sqrt{b}$ yields
\begin{align*}
\mathbb{E}[\norm{X(t) - Y(t)} 1_{t < \tau}]
&\leq \sqrt{4R^2N e^{-\gamma t/N}
+ \frac{C_c^2}{4 \gamma^2}} \\
&\leq 2R \sqrt{N} e^{-\gamma t/(2N)}
+ \frac{C_c}{2 \gamma}.
\end{align*}

Fix $0 <\delta_0 < \min(\delta,\rho_0)$. For fixed $R$, for large $N$, $\norm{X_0/N - y^*} \leq \delta_0$
and $\norm{Y_0/N - y^*} \leq \delta_0$.
Applying \cref{lem:stay} to the two marginals with $0 < \delta_0 < \rho_0$, and taking a union bound yields $\mathbb{P}(\tau\le Ns)=o(1)$, uniformly over the stated initial conditions; indeed $s$ is fixed thus $Ns\le C_MN\log N$ for all large $N$.

For any coupled pair of random states $(U,V)$ and any Markov kernel $P$,
\[
 \dtv{\E[P(U,\cdot)]}{\E[P(V,\cdot)]}
 \le\E\bigl[\dtv{P(U,\cdot)}{P(V,\cdot)}\bigr].
\]

By the semigroup property,
$P^N_{N(s+u_B)} = P^N_{Nu_B} P^N_{Ns}$.
Thus,
$P^N_{N(s+u_B)}(X_0,\cdot)
= \mathbb{E}[P_{Nu_B}^N(X(Ns), \cdot)]$.

Thus,
$$
||\mathbb{P}^N_{N(s+u_B)}(X_0,\cdot)
- \mathbb{P}^N_{N(s+u_B)}(Y_0,\cdot)||_{TV}
\leq
\mathbb{E}[||P_{Nu_B}^N(X(Ns), \cdot)
- P_{Nu_B}^N(Y(Ns), \cdot)||_{TV}].
$$

On $\{Ns<\tau\}$, both states meet the hypothesis of
\cref{lem:smoothing}; on the complement the total variation
is at most one. Therefore
\begin{align*}\label{eq:mixture-local}
 \dtv{P_{N(s+u_B)}^N(X_0,\cdot)}{P_{N(s+u_B)}^N(Y_0,\cdot)}
 &\le\mathbb{P}(\tau\le Ns)
 +\frac{K_B}{\sqrt N}
   \E\!\left[\norm{X(Ns)-Y(Ns)}\1_{\{Ns<\tau\}}\right] \\
 &\le \frac{K_B}{\sqrt{N}}
   (2R\sqrt{N} e^{-\gamma s/2}) + o(1)\\
 &\le 2 K_B R e^{-\gamma s / 2} + o(1).
\end{align*}

Taking the uniform limit superior proves \eqref{eq:local-TV}.

\end{proof}
Combining previously obtained estimates yields the following final proposition.

\begin{proposition}\label{prop:upper}
For every $\eps>0$ there is $b_\eps<\infty$ such that
$d_N(T_N+b_\eps N)\le\eps$ for all sufficiently large admissible $N$.
\end{proposition}
\begin{proof}

Start two chains from arbitrary deterministic states $X_0,Y_0$ and at time $T_N$ couple their laws independently. By \cref{prop:tight}, the probability that at $T_N$ either state is outside the $R\sqrt N$ ball is at most $2C_0/R^2+2\eta_N$ for $R\ge R_0$ by the union bound. Denote this event by $A_{T_N}$.

By the semigroup property and convexity of total variation,

\begin{align*}
&\dtv{P^N_{T_N+N(s+u_B)}(X_0,\cdot)}
     {P^N_{T_N+N(s+u_B)}(Y_0,\cdot)}
\\
&\quad\leq
\mathbb{E}\!\left[
    \dtv{P^N_{N(s+u_B)}(X(T_N),\cdot)}
         {P^N_{N(s+u_B)}(Y(T_N),\cdot)}
    \mathbf{1}_{A_{T_N}^c}
\right]
+\mathbb{P}(A_{T_N})
\\
&\quad\leq 2K_B R e^{-\gamma s/2} +o(1)+2C_0/R^2+2\eta_N,
\end{align*}

where \cref{lem:localTV} is applied uniformly on $A^c_{T_N}$. Taking the maximum over $X_0,Y_0$ an using $d_N \leq \bar{d}_N$ gives

\begin{equation}\label{eq:upper}
 \limsup_{N\to\infty}d_N(T_N+N(s+u_B))
 \le 2C_0/R^2+2K_BR e^{-\gamma s/2}.
\end{equation}
Choose a fixed $R\ge R_0$ with $2C_0/R^2\le\eps/4$.
Then choose a fixed $s\ge0$ with $2K_BR e^{-\gamma s/2}\le\eps/4$.
The limit superior in \eqref{eq:upper} is at most $\eps/2<\eps$, so
the desired inequality holds for all sufficiently large $N$, with
$b_\eps=s+u_B$.
\end{proof}

\section{The cutoff lower bound}\label{sec:lower}
This section establishes the lower bound on the mixing time.

\begin{proposition}\label{prop:lower}
There exist $a_0,C_-<\infty$ such that, for every fixed $a\ge a_0$,
\begin{equation}\label{eq:lower}
 \liminf_{N\to\infty}d_N(T_N-aN)
 \ge 1-C_-e^{-2\kappa_*a}.
\end{equation}

\end{proposition}

\begin{proof}
Take $z^0 \in \mathcal{Y},\theta > 0$ from \eqref{eq:slow} from \cref{prop:sharp_decay}, so that
$\norm{z^0-y^*}<\delta/2$ and
\[
 \norm{\phi_u(z^0)-y^*}
 \ge \frac{\theta}{2}e^{-\kappa_*u},
 \qquad \forall u\ge0.
\]

Recall that $a_N=(\log N)/(2\kappa_*)$ and $T_N=Na_N$.

By \cref{lem:round}, for every admissible $N$, choose a deterministic
$X_N\in\XN$ such that
\[
 |(X_N)_e-Nz_e^0|<1,\qquad e\in E.
\]
By the definition of the weighted norm,
\[
 \norm{X_N/N-z^0}^2
 =\frac{1}{N^2}\sum_{e\in E}
   \frac{((X_N)_e-Nz_e^0)^2}{y_e^*}
 \le \frac{1}{N^2}\sum_{e\in E}\frac{1}{y_e^*}.
\]
Write $x_N := X_N/N$. Thus, setting $C_{\rm rd}:=\left(\sum_{e\in E}\frac{1}{y_e^*}\right)^{1/2}$,
we have
\[
 \norm{x_N-z^0}\le \frac{C_{\rm rd}}{N}.
\]
In particular,
\[
 \norm{x_N-y^*}
 \le \norm{x_N-z^0}+\norm{z^0-y^*}
 <\frac{C_{\rm rd}}{N}+\frac{\delta}{2}
 \le\delta,
\]
for all sufficiently large $N$.

Since both $x_N$ and $z^0$ lie in the $\delta$-ball, \cref{prop:sharp_decay} gives
\[
 \norm{\phi_u(x_N)-\phi_u(z^0)}
 \le e^{-\gamma u}\norm{x_N-z^0}
 \le \frac{C_{\rm rd}}{N},
 \qquad \forall u\ge0.
\]
Combining this with \eqref{eq:slow} and the triangle inequality,
we obtain
\begin{align*}
 \norm{\phi_u(x_N)-y^*}
 &\ge \norm{\phi_u(z^0)-y^*}
      -\norm{\phi_u(x_N)-\phi_u(z^0)}\\
 &\ge \frac{\theta}{2}e^{-\kappa_*u}
      -\frac{C_{\rm rd}}{N}.
\end{align*}

Fix $a\ge0$. For all sufficiently large $N$, we have
$u:=a_N-a\ge0$. Since $e^{-\kappa_*a_N}=N^{-1/2}$, the preceding estimate becomes
\[
 \norm{\phi_{a_N-a}(x_N)-y^*}
 \ge \frac{\theta e^{\kappa_*a}}{2\sqrt N}
      -\frac{C_{\rm rd}}{N}.
\]
For fixed $a$, the rounding error is negligible compared with
$N^{-1/2}$. More precisely, for all sufficiently large $N$,
\[
 \frac{C_{\rm rd}}{N}
 \le \frac{\theta e^{\kappa_*a}}{4\sqrt N}.
\]
Consequently,
\begin{equation}\label{eq:slowN}
 \norm{\phi_{a_N-a}(x_N)-y^*}
 \ge \frac{\theta e^{\kappa_*a}}{4\sqrt N}
 =\frac{2r_a}{\sqrt N},
 \qquad r_a:=\frac{\theta e^{\kappa_*a}}{8}.
\end{equation}

Define the event
\[
 A_{N,a}
 :=\{X\in\XN:\norm{X-Ny^*}>r_a\sqrt N\}.
\]
We first show that the chain started from $X_N$ belongs to
$A_{N,a}$ with high probability at time
$Nu=N(a_N-a)=T_N-aN$.

On the event $\{X(Nu)\notin A_{N,a}\}$, we have
\[
 \norm{X(Nu)/N-y^*}\le \frac{r_a}{\sqrt N}.
\]
Hence, by \eqref{eq:slowN} and the triangle inequality,
\begin{align*}
 \norm{X(Nu)/N-\phi_u(x_N)}
 &\ge \norm{\phi_u(x_N)-y^*}
      -\norm{X(Nu)/N-y^*}\\
 &\ge \frac{2r_a}{\sqrt N}-\frac{r_a}{\sqrt N}
 =\frac{r_a}{\sqrt N}.
\end{align*}
Therefore,
\[
 \{X(Nu)\notin A_{N,a}\}
 \subseteq
 \left\{
   \norm{X(Nu)/N-\phi_u(x_N)}
   \ge \frac{r_a}{\sqrt N}
 \right\}.
\]

The initial density $x_N$ lies in the $\delta$-ball, and
\[
 0\le u=a_N-a\le \frac{\log N}{2\kappa_*}.
\]
Thus \cref{lem:fluct} applies at time $u$ and yields
\begin{align*}
 P_{N(a_N-a)}^N(X_N,A_{N,a}^c)
 &\le
 \mathbb{P}_{X_N}\!\left(
   \norm{X(Nu)/N-\phi_u(x_N)}
   \ge \frac{r_a}{\sqrt N}
 \right)\\
 &\le \frac{C_F}{r_a^2}
      +O\!\left(\frac{\log N}{N}\right).
\end{align*}
Equivalently,
\[
 P_{N(a_N-a)}^N(X_N,A_{N,a})
 \ge 1-\frac{C_F}{r_a^2}
       -O\!\left(\frac{\log N}{N}\right).
\]

We next bound the stationary probability of the same event.
Since $r_a=\theta e^{\kappa_*a}/8$ tends to infinity as
$a\to\infty$, choose $a_0\ge0$ such that
$r_a\ge R_0$ for every $a\ge a_0$.
For such $a$, \eqref{eq:tight-stat} gives
\[
 \pi_N(A_{N,a})
 \le \frac{C_0}{r_a^2}+\eta_N.
\]

Fix $a\ge a_0$. By the definition of the worst-case total variation
distance, we may obtain a lower bound by starting from $X_N$ and
testing against the single event $A_{N,a}$. Since
$N(a_N-a)=T_N-aN$, this gives
\begin{align*}
 d_N(T_N-aN)
 &\ge
 \left\|P_{N(a_N-a)}^N(X_N,\cdot)-\pi_N\right\|_{\mathrm{TV}}\\
 &\ge
 P_{N(a_N-a)}^N(X_N,A_{N,a})-\pi_N(A_{N,a})\\
 &\ge
 1-\frac{C_F+C_0}{r_a^2}
 -O\!\left(\frac{\log N}{N}\right)-\eta_N.
\end{align*}

For each fixed $a\ge a_0$, both error terms tend to zero as
$N\to\infty$. Taking the limit inferior therefore yields
\[
 \liminf_{N\to\infty}d_N(T_N-aN)
 \ge 1-\frac{C_F+C_0}{r_a^2}.
\]
Finally,
\[
 r_a^{-2}=64\theta^{-2}e^{-2\kappa_*a}.
\]
Thus \eqref{eq:lower} holds with
\[
 C_-:=64\theta^{-2}(C_F+C_0),
\]
which is finite and independent of $a$ and $N$.
\end{proof}

\begin{proof}[Conclusion of the proof of \cref{thm:main}]
Recall that $d_N(t)$ is non-increasing. Indeed, for a Markov kernel $P$, total variation contracts. Together with stationarity, this proves that $d_N(t)$ is nonincreasing.

Letting $a$ go to infinity in \Cref{prop:lower} proves
\begin{equation}
 \lim_{a\to\infty}\liminf_{N\to\infty}d_N(T_N-aN)=1.
\end{equation}

\Cref{prop:upper} and monotonicity of the distance in total variation proves 

\begin{equation}
 \lim_{a\to\infty}\limsup_{N\to\infty}d_N(T_N+aN)=0.
\end{equation}
\end{proof}

\section{AI-use statement}
AI was used to correct typos and formatting, make minor corrections, and improve formulations and the quality of the language. The authors take full responsibility for the ideas, results and proofs.

\bibliographystyle{alpha}
\bibliography{biblio}

\end{document}